\documentclass[11pt,a4paper,twoside]{article}

\usepackage{iftex}
\usepackage[T1]{fontenc}
\ifPDFTeX
  \usepackage[utf8]{inputenc}
\fi
\usepackage{lmodern}
\usepackage{indentfirst}
\usepackage{amsmath,amsthm,amssymb,mathtools,mathrsfs,bm,esint}
\usepackage{enumitem}
\usepackage{booktabs}
\usepackage{aliascnt}
\usepackage{geometry}
\usepackage{xcolor}
\usepackage{microtype}
\usepackage{fancyhdr}
\usepackage[
  colorlinks=true,
  linkcolor=blue!45!black,
  citecolor=blue!45!black,
  urlcolor=blue!45!black
]{hyperref}
\usepackage[nameinlink,capitalise,noabbrev]{cleveref}

\allowdisplaybreaks[3]
\numberwithin{equation}{section}

\newtheoremstyle{paperplain}{0.65em}{0.65em}{\itshape}{}%
  {\bfseries}{.}{0.5em}{}
\theoremstyle{paperplain}
\newtheorem{theorem}{Theorem}[section]
\newaliascnt{proposition}{theorem}
\newtheorem{proposition}[proposition]{Proposition}
\aliascntresetthe{proposition}
\newaliascnt{lemma}{theorem}
\newtheorem{lemma}[lemma]{Lemma}
\aliascntresetthe{lemma}
\newaliascnt{corollary}{theorem}

\aliascntresetthe{corollary}
\newtheoremstyle{paperremark}{0.65em}{0.65em}{\normalfont}{}%
  {\bfseries}{.}{0.5em}{}
\theoremstyle{paperremark}
\newaliascnt{remark}{theorem}

\aliascntresetthe{remark}
\newaliascnt{definition}{theorem}

\aliascntresetthe{definition}
\newaliascnt{assumption}{theorem}

\aliascntresetthe{assumption}
\crefname{theorem}{Theorem}{Theorems}
\crefname{proposition}{Proposition}{Propositions}
\crefname{lemma}{Lemma}{Lemmas}
\crefname{corollary}{Corollary}{Corollaries}
\crefname{remark}{Remark}{Remarks}
\crefname{definition}{Definition}{Definitions}
\crefname{assumption}{Assumption}{Assumptions}

\newcommand{\runningtitle}{}
\let\originaltitle\title
\renewcommand{\title}[2][]{%
  \originaltitle{#2}%
  \if\relax\detokenize{#1}\relax
    \gdef\runningtitle{#2}%
  \else
    \gdef\runningtitle{#1}%
  \fi
}

\newcommand{\tr}{\operatorname{tr}}

\newcommand{\Ric}{\operatorname{Ric}}

\newcommand{\cA}{\mathcal A}
\newcommand{\cM}{\mathcal M}
\newcommand{\cL}{\mathcal L}

\newcommand{\cJ}{\mathscr J}

\newcommand{\cP}{\mathscr P}

\newcommand{\N}{\mathbb N}

\title[Nonlinear cells and indicial structure for sigma-k equations]{\textbf{Nonlinear Spherical Cells and Indicial Structure for High-Dimensional Degenerate $\sigma_k$-Yamabe Green Ends}}

\author{%
  \textbf{Fei Han}
  \and
  \textbf{Yan Ma}\thanks{Corresponding author.}
}

\date{}

\makeatletter
\newcommand{\printfirstpagebottommatter}{%
  \begingroup
  \renewcommand{\thefootnote}{}%
  \renewcommand{\@makefntext}[1]{\noindent##1}%
  \footnotetext[0]{%
    \textit{Keywords.}
    Degenerate $\sigma_k$-Yamabe equation,
    $\Gamma_k$-Green functions,
    asymptotic expansions,
    Newton tensors,
    indicial roots,
    nonlinear spherical problems.
    \par\smallskip
    \textit{2020 Mathematics Subject Classification.}
    35J60, 35B40, 53C21.%
  }%
  \endgroup
}
\makeatother
\newcommand{\printauthorinformation}{%
  \par\bigskip
  \begingroup
  \small
  \setlength{\parindent}{0pt}%

  \noindent
  \textsc{Fei Han}: \href{mailto:137823121@qq.com}{137823121@qq.com}\par
  School of Mathematics Sciences, Xinjiang Normal University,
  No.~102, Xinyi Road, Shayibake District, Urumqi, 830054,
  Xinjiang Uygur Autonomous Region, China

  \par\medskip

  \noindent
  \textsc{Yan Ma}: \href{mailto:Mayan94743369@163.com}{Mayan94743369@163.com}\par
  Department of Mathematics, College of Science, Shihezi University, 
  No.~221, Beisi Road, Shihezi, 832003,
  Xinjiang Uygur Autonomous Region, China\par
  \textit{Corresponding author.}
  
\endgroup
}

\hypersetup{
  pdftitle={Nonlinear Spherical Cells and Indicial Structure
  for High-Dimensional Degenerate sigma-k-Yamabe Green Ends},
  pdfauthor={Fei Han and Yan Ma}
}
 
\begin{document}

\maketitle
\printfirstpagebottommatter

\begin{abstract}
We study normalized $\Gamma_k$-Green functions for the degenerate $\sigma_k$-Yamabe equation on smooth compact strictly $\Gamma_k$-admissible Riemannian manifolds of dimension $n>4k$, where $k\geq 2$. We obtain asymptotic expansions at poles with nonzero Weyl curvature. The leading curvature correction is determined by a nonlinear
equation on the sphere. We prove that this equation has a unique smooth positive solution and that the corresponding Newton tensor is positive definite.
The associated indicial family has a uniformly strictly concave principal eigenvalue curve and a unique positive principal indicial root. We obtain the expansion up to and including the order given by this root. At integer resonance, a logarithmic term may appear, depending on an adjoint Fredholm solvability condition. The proof uses two-mode comparison and regularity estimates for small perturbations. A primal-adjoint Wronskian gives a formula for the first coefficient determined by global data. For $n=14$ and $k=3$, we construct a strictly $\Gamma_3$-admissible metric on a compact manifold for which the principal indicial root is $\frac{37-\sqrt{5}}{11}$. This example shows that the principal indicial root need not be an integer or equal to the formal reflection exponent.
\end{abstract}

\section{Introduction}\label{sec:introduction}
Let $(M^n,g)$ be a smooth, closed, connected Riemannian manifold, and
let
\[
 A_g=\frac{1}{n-2}\left(\operatorname{Ric}_g-
 \frac{R_g}{2(n-1)}g\right)
\]
be its Schouten tensor. For $1\leq j\leq n$, denote by $\sigma_j$
the $j$th elementary symmetric function. The G{\aa}rding cone
$\Gamma_k$ is defined by
\[
 \Gamma_k=\{\lambda\in\mathbb R^n:\sigma_j(\lambda)>0,
 \ 1\leq j\leq k\}.
\]
For a symmetric $(0,2)$-tensor $B$, let $\lambda_g(B)$ denote the
eigenvalues of $g^{-1}B$. Throughout the paper, we assume
\[
 k\geq2,\qquad n>4k,\qquad
 \lambda_g(A_g)\in\Gamma_k\quad\text{on }M.
\]
Thus $(M,g)$ is strictly $\Gamma_k$-admissible.

Let $S\subset M$ be a nonempty finite set. For a positive function $v$
on $M\setminus S$, set $g_v=v^{\frac{4}{n-2}}g$. We consider the degenerate
$\sigma_k$-Yamabe equation
\begin{equation}\label{eq:green-original}
 \begin{cases}
  \sigma_k\bigl(\lambda_{g_v}(A_{g_v})\bigr)=0
      &\text{in }M\setminus S,\\
  \lambda_{g_v}(A_{g_v})\in\overline{\Gamma_k}
      &\text{in }M\setminus S,\\
  \displaystyle\lim_{x\to p}d_g(x,p)^{n-2}v(x)=1
      &\text{for all }p\in S.
 \end{cases}
\end{equation}
The equation and the admissibility condition are understood in the
viscosity sense \cite{CIL1992,LiNguyenGreen}. The first two conditions are equivalent to
$\lambda_{g_v}(A_{g_v})\in\partial\Gamma_k$. By the conformal
transformation formula for the Schouten tensor, the equation in
\eqref{eq:green-original} can be written as
\begin{equation}\label{eq:green-fixed-background}
 \begin{aligned}
 \sigma_k\Biggl(g^{-1}\Biggl[
 A_g-\frac{2}{n-2}\frac{\nabla_g^2v}{v}
       +\frac{2n}{(n-2)^2}\frac{dv\otimes dv}{v^2}
       -\frac{2}{(n-2)^2}\frac{|\nabla_gv|_g^2}{v^2}g
 \Biggr]\Biggr)=0.
 \end{aligned}
\end{equation}
Here $\nabla_g^2v$ is the Hessian of $v$. The admissibility
condition in \eqref{eq:green-original} is imposed throughout. Since
\[
 \mu^+_{\Gamma_k}=\frac{n-k}{k}>1,
\]
the existence and uniqueness theorem of Li--Nguyen
\cite[Theorem 1.2]{LiNguyenGreen} gives a normalized Green function
$v\in C^{1,1}_{\mathrm{loc}}(M\setminus S)$. We study its
asymptotic behavior at a pole $p\in S$ where
$\operatorname{Weyl}_g(p)\neq0$.

The Green function of the conformal Laplacian and its relation to
asymptotically flat geometry were studied by Lee--Parker
\cite{LeeParker}. For fully nonlinear equations, the theory of
admissible Hessian operators was developed in \cite{CNS,WangHessian},
and conformally invariant equations were studied by Li--Li
\cite{LiLi}. Results on degenerate conformally invariant equations,
comparison principles and regularity can be found in
\cite{Li2007,Li2009,LiNguyenWang}.
Trudinger--Wang \cite{TW1,TW2,TW3} developed Hessian measures
and their weak continuity.
The $\sigma_k$-Yamabe equation was studied by Viaclovsky
\cite{Viaclovsky2000}.

Han--Li--Teixeira \cite{HLT} studied isolated singularities of
$\sigma_k$-Yamabe equations with nonzero $\sigma_k$-curvature.
Han--Li--Li \cite{HLL} obtained higher-order expansions near
singular model solutions. Deng and Lu \cite{DengLu2026} studied
normalized $\Gamma_2$-Green functions. In the present problem, the
Schouten eigenvalues lie on $\partial\Gamma_k$ and the metric after
inversion tends to the Euclidean metric. For $k\geq2$,
$D\sigma_k(0)=0$, so linearization at the zero matrix gives the zero
operator. We therefore first determine the leading curvature term
and then study its linearization. For $k\geq3$, the leading Newton
tensor need not be divergence-free. This also affects the indicial
roots and the flux identity.

Fix $p\in S$ with $\operatorname{Weyl}_g(p)\neq0$. We use a smooth
Ricci-normalized conformal metric $\bar g$ at $p$, as described in
Section~\ref{sec:green-end}. Write
\[
 \bar g=\omega^{\frac{4}{n-2}}g,\qquad
 \omega(p)=1,\qquad \nabla_g\omega(p)=0,\qquad
 \bar v=\frac{v}{\omega}.
\]
Then $g_v=\bar v^{\frac{4}{n-2}}\bar g$. Let $x$ be geodesic coordinates
for $\bar g$ centered at $p$, and put
\[
 y=\frac{x}{|x|^2},\qquad r=|y|,\qquad
 \theta=\frac{y}{r},\qquad \iota(y)=\frac{y}{|y|^2}.
\]
Set
\begin{equation}\label{eq:kelvin-factors-intro}
 g_\infty=r^4\iota^*\bar g,\qquad
 W(y)=r^2\bar v(\iota(y))^{-\frac{2}{n-2}}.
\end{equation}
It follows that $\iota^*g_v=W^{-2}g_\infty$ and $W\to1$ uniformly
as $r\to\infty$. In these coordinates, $W$ satisfies
\begin{equation}\label{eq:green-kelvin-intro}
 \sigma_k\!\left(
 g_\infty^{-1}\left[
 W^2A_{g_\infty}+W\nabla_{g_\infty}^2W
 -\frac12|\nabla_{g_\infty}W|_{g_\infty}^2g_\infty
 \right]\right)=0,
\end{equation}
with the eigenvalues of the matrix inside $\sigma_k$ in
$\overline{\Gamma_k}$. These conditions hold in the viscosity sense.
The strict admissibility assumption is imposed on the original
metric $g$.

Let $C_0(\theta)$ denote the coefficient of $r^{-4}$ in
$g_\infty^{-1}A_{g_\infty}$ in the inverted coordinates, and set
\[
 \alpha=\frac{n}{k}-2>2.
\]
For $\phi\in C^\infty(\mathbb S^{n-1})$, define
\[
 K_\mu[\phi]=r^{\mu+2}D^2\bigl(-r^{-\mu}\phi(\theta)\bigr),
\]
where $D^2$ is the Euclidean Hessian. By homogeneity,
$K_\mu[\phi]$ depends only on $\theta$. For $A,B\in\operatorname{Sym}(n)$, write
$A:B=\operatorname{tr}(AB)$. Define the Newton tensor
$T^{k-1}(A)$ by
\[
 \left.\frac{d}{dt}\sigma_k(A+tB)\right|_{t=0}
 =T^{k-1}(A):B.
\]
The condition $n>4k$ implies
\[
 H_2=\operatorname{diag}(-6,2,\ldots,2)\in\Gamma_k.
\]
The first correction to $W$ is of order $r^{-2}$ and is determined
by a nonlinear equation on $\mathbb S^{n-1}$. Our first result is
the following.

\begin{theorem}[Nonlinear equation on the sphere]
\label{thm:first-cell}
Assume $k\geq2$ and $n>4k$.
Let $C_0$ be a smooth symmetric matrix field on $\mathbb S^{n-1}$
such that
\[
 C_0\theta=0,\qquad \operatorname{tr}C_0=0,\qquad
 C_0\not\equiv0.
\]
Then there is a unique smooth positive function $\varphi_2$ on
$\mathbb S^{n-1}$ satisfying
\begin{equation}\label{eq:first-cell}
 K_2[\varphi_2]+C_0\in\partial\Gamma_k.
\end{equation}
Moreover, for some $c_0>0$,
\begin{equation}\label{eq:newton-positive}
 T^{k-1}\bigl(K_2[\varphi_2]+C_0\bigr)\geq c_0I.
\end{equation}
\end{theorem}

The proof uses approximations at positive levels.
We establish a uniform positive lower bound for the Newton
tensor before applying elliptic regularity \cite{Caffarelli1989,TosattiEtAl}.

For the coefficient $C_0$ arising from the metric, the normalized
Green function has the expansion
\begin{equation}\label{eq:first-cell-realization}
 W(r,\theta)=1-r^{-2}\varphi_2(\theta)+O(r^{-\gamma})
 \qquad \text{for }2<\gamma<\min\{3,\alpha\}.
\end{equation}
This estimate follows from a comparison argument using strict
barriers, without assuming Hessian bounds for the rescaled Green
function.

By the positivity of the Newton tensor in
\eqref{eq:newton-positive}, we can linearize at the leading term.
Set
\begin{equation}\label{eq:Lmu-def-intro}
 S_4=K_2[\varphi_2]+C_0,\qquad
 L_\mu\phi=T^{k-1}(S_4):K_\mu[\phi].
\end{equation}
Let $\lambda(\mu)$ be the principal eigenvalue of $L_\mu$.
The operator $L_\mu$ need not be self-adjoint.
Let $L_\mu^*$ denote its adjoint in $L^2(\mathbb S^{n-1})$
and set $L_\mu'=\partial_\mu L_\mu$.

\begin{theorem}[Principal indicial root]
\label{thm:indicial-main}
There is a unique number $\mu_*\geq\alpha$ such that
\[
 \lambda(0)=\lambda(\mu_*)=0,
\]
and
\[
 \lambda(\mu)>0\quad\text{for }0<\mu<\mu_*,
 \qquad
 \lambda(\mu)<0\quad\text{for }\mu>\mu_*.
\]
The function $\lambda$ is uniformly strictly concave.
For every $0<\beta<1$, the map
\[
 L_\mu:C^{2,\beta}(\mathbb S^{n-1})
       \longrightarrow C^{0,\beta}(\mathbb S^{n-1})
\]
is an isomorphism for $0<\mu<\mu_*$.
At $\mu=\mu_*$,
\[
 \ker L_{\mu_*}=\operatorname{span}\{\psi_*\},\qquad
 \ker L_{\mu_*}^*=\operatorname{span}\{\psi_*^\dagger\},
\]
where $\psi_*,\psi_*^\dagger>0$ are normalized by
\[
 \int_{\mathbb S^{n-1}}\psi_*\,d\theta=1,\qquad
 \langle\psi_*^\dagger,\psi_*\rangle=1.
\]
In particular,
\begin{equation}\label{eq:tau-negative-intro}
 \tau_*:=\langle\psi_*^\dagger,L_{\mu_*}'\psi_*\rangle
 =\lambda'(\mu_*)<0.
\end{equation}
For every real $\mu$, the operator $L_\mu$ is Fredholm of
index zero.
\end{theorem}

The proof uses the positivity of the Newton tensor and
principal eigenvalue theory \cite{BNV,Schaefer}.

The invertibility of $L_\mu$ below $\mu_*$ allows us to
determine the local coefficients successively.
If $\mu_*$ is an integer, the adjoint kernel gives the Fredholm
solvability condition.
Our main result is the following.

\begin{theorem}[Expansion at a pole with nonzero Weyl curvature]
\label{thm:high-dim-main}
Under the geometric assumptions above, set
\[
 m=\mu_*,\qquad J_*=\lceil m\rceil-1.
\]
The function $W$ is smooth for all sufficiently large $r$.
There are unique local coefficients
$\varphi_2,\ldots,\varphi_{J_*}\in C^\infty(\mathbb S^{n-1})$
determined by the finite recursion in
Section~\ref{sec:local-parametrix}.
For every $\mu$ with $J_*<\mu<m$,
\begin{equation}\label{eq:local-param-intro}
 W=1-\sum_{j=2}^{J_*}r^{-j}\varphi_j+O(r^{-\mu}).
\end{equation}

If $m\notin\mathbb N$, there is a unique $B_*\in\mathbb R$ such
that
\begin{equation}\label{eq:noninteger-global-intro}
 W=1-\sum_{j=2}^{\lfloor m\rfloor}r^{-j}\varphi_j
   +B_*r^{-m}\psi_*+o(r^{-m}).
\end{equation}

If $m\in\mathbb N$, there is a unique $B_*\in\mathbb R$ such
that
\begin{equation}\label{eq:integer-global-intro}
 \begin{aligned}
 W={}&1-\sum_{j=2}^{m-1}r^{-j}\varphi_j
       +a_{\log}r^{-m}\log r\,\psi_*\\
    &\quad-r^{-m}\varphi_m
       +B_*r^{-m}\psi_*+o(r^{-m}).
 \end{aligned}
\end{equation}
In the integer case, let $G_m$ be the inhomogeneous term at
order $m$ in the local recursion.
Then
\begin{equation}\label{eq:alog-intro}
 \begin{aligned}
 a_{\log}=-\frac{\langle\psi_*^\dagger,G_m\rangle}{\tau_*},\quad L_m\varphi_m+G_m+a_{\log}L_m'\psi_*=0,\quad \langle\psi_*^\dagger,\varphi_m\rangle&=0.
 \end{aligned}
\end{equation}
All remainders are uniform in $\theta$.

Let $W_0$ be the sum of the local terms in
\eqref{eq:noninteger-global-intro} or
\eqref{eq:integer-global-intro}, without the term containing
$B_*$ and the remainder.
For sufficiently large $r$, set
\[
 h=\log W-\log W_0,\qquad d=4(k-1).
\]
Define
\[
 N_\infty=r^{-d}T^{k-1}(S_4),
 \qquad
 v_*=r^{-(n-d-2-m)}\psi_*^\dagger.
\]
The function $v_*$ is a positive homogeneous solution of the
adjoint equation for the limiting operator.
Set
\[
 \mathcal J[h]^i
 =\sum_{j=1}^n
 \left(
 v_*N_\infty^{ij}\partial_jh
 -h\,\partial_j(v_*N_\infty^{ij})
 \right).
\]
Then
\begin{equation}\label{eq:main-flux}
 B_*=\frac{1}{\tau_*}
 \lim_{r\to\infty}
 \int_{|y|=r}\mathcal J[h]\cdot e_r\,dS,
\end{equation}
where $e_r=\frac{y}{|y|}$ is the outward unit normal.
The limit exists, and
\[
 |D^jh|=O(r^{-m-j}),
 \qquad j=0,1,2.
\]
Moreover,
\[
 D^j\bigl(h-B_*r^{-m}\psi_*\bigr)=o(r^{-m-j}),
 \qquad j=0,1,2,
\]
uniformly on spheres.
The flux in \eqref{eq:main-flux} converges at rate
$O(r^{-\eta})$ for some $\eta>0$.
\end{theorem}

The proof uses barriers constructed from two indicial modes
to obtain the estimate at the critical order.
We establish regularity on annuli by solving local Dirichlet
problems and applying Savin's theorem \cite{Savin2007}.
For an extension of this theorem, see Fan \cite{Fan2026}.
A Liouville theorem on the cylinder and a Wronskian identity
for the limiting operator and its adjoint give the formula
for $B_*$.

For $k\geq3$, the leading Newton tensor need not be
divergence-free.
The following example shows that the principal indicial root
need not equal the formal reflection exponent $n-4k+2$.

\begin{theorem}[A nonintegral principal indicial root]
\label{thm:geometric-model}
There exist a smooth Riemannian metric $g$ on $\mathbb S^{14}$
with positive definite Schouten tensor and a point
$p\in\mathbb S^{14}$ with nonzero Weyl curvature such that
the normalized $\Gamma_3$-Green function with pole $p$ has
positive principal indicial root
\[
 m=\frac{37-\sqrt{5}}{11}\in(3,4).
\]
This root is not an integer and differs from the formal
reflection exponent $n-4k+2=4$.
The expansion in Theorem~\ref{thm:high-dim-main} holds for
this Green function.
\end{theorem}

We do not claim that the coefficient $B_*$ in this example
is nonzero.

To prove Theorem~\ref{thm:geometric-model}, we first construct
an algebraic Weyl tensor and compute the positive principal
indicial root of the corresponding model.
We then perturb the round metric on $\mathbb S^{14}$
to realize a nonzero multiple of this tensor at a point,
while keeping the Schouten tensor positive definite.
The resulting indicial family is a positive constant
multiple of the model family and has the same positive
principal indicial root.

The remainder of the paper is organized as follows.
In Section~\ref{sec:green-end}, we establish the geometric
properties of the inverted metric and prove the cone
inequalities and comparison results.
In Section~\ref{sec:nonlinear-cell}, we prove
Theorem~\ref{thm:first-cell}.
In Section~\ref{sec:indicial-parametrix}, we study the
indicial family and its adjoint and prove
Theorem~\ref{thm:indicial-main}.
In Sections~\ref{sec:local-parametrix}--\ref{sec:adjoint-flux},
we prove Theorem~\ref{thm:high-dim-main}.
We first construct the local expansion and treat the
integer resonance. We then establish the critical-order
estimate and derive the adjoint flux formula.
Finally, in Section~\ref{sec:geometric-realization},
we prove Theorem~\ref{thm:geometric-model} by constructing
a compact metric with a nonintegral principal indicial root.

\section{Preliminaries}\label{sec:green-end}

\subsection{Kelvin coordinates and curvature}

Let $p$ be a pole of the normalized Green function $v$.
In the Kelvin coordinates $y$, set
\[
 r=|y|,\qquad \theta=\frac{y}{r}\in\mathbb S^{n-1},\qquad
 \alpha=\frac{n}{k}-2.
\]
We write $D$ and $D^2$ for the Euclidean gradient and Hessian, respectively. On $\mathbb S^{n-1}$, we use $\nabla_S$, $\nabla_S^2$ and $\Delta_S$ for the gradient,
Hessian and Laplacian, respectively. We use the convention $\Delta_S=\operatorname{tr}_{g_S}\nabla_S^2$. For $P\in\operatorname{Sym}(n)$, we write
\[
 |P|=(P:P)^{\frac{1}{2}}.
\]

For $1\le j\le m$, let $\Gamma_j^{(m)}$ be the G{\aa}rding cone
in $\mathbb R^m$. We write $\Gamma_j=\Gamma_j^{(n)}$.
For a symmetric matrix $A$, we use $A\in\Gamma_j$ to mean
$\lambda(A)\in\Gamma_j$.
For $A\in\operatorname{Sym}(n)$, set
$\sigma_j(A)=\sigma_j(\lambda(A))$ and $\sigma_0(A)=1$.

For $A\in\operatorname{Sym}(n)$, define the Newton tensors by
\[
 T^0(A)=I,\qquad
 T^j(A)=\sigma_j(A)I-T^{j-1}(A)A,
 \qquad 1\le j\le n-1.
\]
In particular,
\[
 T^1(A)=\sigma_1(A)I-A.
\]
The Newton identities \cite{Reilly} give
\[
 \operatorname{tr}T^j(A)=(n-j)\sigma_j(A),\qquad
 \operatorname{tr}\bigl(AT^j(A)\bigr)=(j+1)\sigma_{j+1}(A).
\]
For $A,B\in\operatorname{Sym}(n)$ and $0\le j\le n-1$, we have
\[
 D\sigma_{j+1}(A)[B]=T^j(A):B.
\]
If $A\in\Gamma_k$, then \cite[Section~2]{WangHessian}
\[
 T^j(A)>0,\qquad 0\le j\le k-1.
\]
All matrix inequalities are understood in the sense of quadratic forms.

We represent metric endomorphisms by symmetric matrices in the orthonormal frame determined by the positive square root of the inverse metric matrix.
For a nonnegative integer $j$, we write
\[
 E=O_j(r^{-b})\quad\Longleftrightarrow\quad
 |D^\ell E|\le C_\ell r^{-b-\ell},\qquad 0\le\ell\le j,
\]
with derivatives taken componentwise in the specified coordinates or frame.

Recall that the Schouten tensor of $g$ is
\[
 A_g=\frac{1}{n-2}\left(\Ric_g-\frac{R_g}{2(n-1)}g\right).
\]
Under a conformal change $\bar g=e^{2f}g$, it satisfies
\begin{equation}\label{eq:kelvin-conformal-law}
 A_{\bar g}=A_g-\nabla_g^2 f+df\otimes df
              -\frac{1}{2}|df|_g^2g.
\end{equation}
Choose a smooth function $f$ with prescribed two-jet at $p$. Then we have
\[
 f(p)=0,\qquad df(p)=0,\qquad \nabla_g^2 f(p)=A_g(p).
\]
Such a function is obtained by multiplying a quadratic polynomial in normal coordinates by a smooth cutoff function.
Equation~\eqref{eq:kelvin-conformal-law} then gives
\[
 \bar g(p)=g(p),\qquad A_{\bar g}(p)=0,
 \qquad \Ric_{\bar g}(p)=0.
\]
This is the conformal normalization used throughout the paper. See also \cite{LeeParker}.
All higher-order geometric coefficients are computed with respect to $\bar g$ and the fixed frame.
The Weyl tensors of $g$ and $\bar g$ agree at $p$ in the common orthonormal frame.

Write
\[
 \chi=e^{\frac{n-2}{2}f},\qquad
 \bar g=\chi^{\frac{4}{n-2}}g,\qquad \bar v=\chi^{-1}v.
\]
The Green metric is unchanged, since
\begin{equation}\label{eq:kelvin-green-invariance}
 \bar v^{\frac{4}{n-2}}\bar g=v^{\frac{4}{n-2}}g.
\end{equation}
Since $\chi(p)=1$, we have $\bar g(p)=g(p)$. Thus, in geodesic normal coordinates for $\bar g$ centered at $p$, the pole normalization takes the form
\begin{equation}\label{eq:kelvin-pole-normalization}
 \lim_{x\to0}|x|^{n-2}\bar v(x)=1.
\end{equation}
Introduce the Kelvin inversion
\[
 x=\iota(y)=\frac{y}{|y|^2}.
\]
Define the background metric and Green factor by
\begin{equation}\label{eq:F-W-def}
 \begin{aligned}
 g_\infty=r^4\iota^*\bar g,\quad W(y)=r^2\bar v(\iota(y))^{-\frac{2}{n-2}},\quad \iota^*(v^{\frac{4}{n-2}}g)=W^{-2}g_\infty.
 \end{aligned}
\end{equation}
We also use the variables
\[
 U=\bar v^{\frac{\alpha}{n-2}},\qquad
 F=r^{-\alpha}U\circ\iota,\qquad W=F^{-\frac{2}{\alpha}}.
\]
By \eqref{eq:kelvin-pole-normalization}, we have
\begin{equation}\label{eq:kelvin-W-limit}
 \lim_{r\to\infty}\sup_{\theta\in\mathbb S^{n-1}}
 |W(r,\theta)-1|=0.
\end{equation}
We first record the expansion of the background metric and its Schouten tensor.

\begin{lemma}[Kelvin curvature expansion]\label{lem:geometric-jets}
Let $\mathcal W$ denote the Weyl tensor at $p$, with curvature convention
fixed by the normal-coordinate expansion
\begin{equation}\label{eq:kelvin-normal-metric}
 \bar g_{ij}(x)=\delta_{ij}-\frac{1}{3}\mathcal W_{iajb}(p)x^ax^b
                  +O(|x|^3).
\end{equation}
Then
\begin{equation}\label{eq:kelvin-background}
 g_\infty-g_{\mathrm E}=O_j(r^{-2}),\qquad
 (A_{g_\infty})^\sharp=r^{-4}C_0(\theta)+O_j(r^{-5}),
\end{equation}
for every fixed $j$, with
\begin{equation}\label{eq:C0-Weyl}
 (C_0)_{ij}(\theta)=-\frac{2}{3}\mathcal W_{iajb}(p)\theta^a\theta^b,
 \quad C_0\theta=0,\quad \tr C_0=0.
\end{equation}
The matrix field $\widehat C(y)=r^{-4}C_0(\theta)$ is divergence-free in Euclidean coordinates.
If the Weyl tensor at $p$ is nonzero, then $C_0\not\equiv0$.

For $t=R^{-1}$ and $D_R(y)=Ry$, the rescaled metric
$g_t=R^{-2}D_R^*g_\infty$ extends smoothly to $t=0$ on each compact
annulus, with $g_0=g_{\mathrm E}$. The rescaled Schouten endomorphism $t^{-2}(A_{g_t})^\sharp$ also extends smoothly to $t=0$, with limit
$|y|^{-4}C_0(\frac{y}{\left|y\right|})$. Hence, the finite Taylor expansions below hold in each fixed $C^{j,\beta}$ norm on compact annuli.
\end{lemma}
\begin{proof}
Differentiating the inversion gives
\[
 D\iota(y)=r^{-2}P(\theta),\qquad
 P(\theta)=I-2\theta\otimes\theta.
\]
Set
\[
 H_{ij}(y)=\mathcal W_{iajb}(p)y^ay^b.
\]
The symmetries and trace-free property of the Weyl tensor give
\begin{equation}\label{eq:Weyl-H-properties}
 H^T=H,\qquad Hy=0,\qquad
 \tr H=0,\qquad
 \partial_iH_{ij}=0,\qquad \Delta H=0.
\end{equation}
Since $H\theta=0$ and $H$ is symmetric,
\[
 PHP
 =(I-2\theta\otimes\theta)
 H(I-2\theta\otimes\theta)
 =H.
\]
Moreover, the Kelvin inversion satisfies
\[
 D\iota(y)=r^{-2}P(\theta),\qquad P^2=I.
\]
It follows from \eqref{eq:kelvin-normal-metric} that
\begin{align*}
 g_\infty(y)
 &=P(\theta)\bar g(\iota(y))P(\theta)\\
 &=P(\theta)
 \left(I-\frac{1}{3}r^{-4}H(y)
       +O_j(r^{-3})\right)P(\theta)\\
 &=I-\frac{1}{3}r^{-4}H(y)+O_j(r^{-3}).
\end{align*}
Hence,
\begin{equation}\label{eq:kelvin-metric-leading}
 g_\infty=I+b+O_j(r^{-3}),
 \qquad
 b=-\frac{1}{3}r^{-4}H.
\end{equation}
The tensor $b$ is trace-free and divergence-free. The
linearized Euclidean Ricci tensor is therefore $-\frac{1}{2}\Delta b$,
with scalar trace zero. Since $\Delta H=0$, $y\cdot DH=2H$, and
$\Delta r^{-4}=-4(n-6)r^{-6}$, the product rule gives
\[
 \Delta(r^{-4}H)
 =-4(n-6)r^{-6}H-8r^{-6}(y\cdot DH)
 =-4(n-2)r^{-6}H.
\]
The quadratic metric terms contribute $O_j(r^{-6})$ to the curvature.
The cubic Taylor remainder contributes $O_j(r^{-5})$.
Thus
\[
 \Ric_{g_\infty}=-\frac{2(n-2)}{3}r^{-6}H+O_j(r^{-5}),\qquad
 R_{g_\infty}=O_j(r^{-5}).
\] Raising an index and passing to the
specified orthonormal frame changes the leading term only by
$O_j(r^{-6})$. Thus the Schouten definition yields
\[
 (A_{g_\infty})^\sharp=-\frac{2}{3}r^{-6}H+O_j(r^{-5}).
\]
The trace and divergence of $r^{-6}H$ vanish since $Hy=0$.
If $H(y)=0$ for every $y$, polarization and the curvature symmetries imply $\mathcal W=0$.

For the differentiated assertion, the exact components on a fixed
annulus are
\[
 g_t(y)=P(\theta)\bar g\left(\frac{ty}{|y|^2}\right)P(\theta).
\]
This expression is smooth in $(t,y)$, including at $t=0$, and $g_t-I=O(t^2)$ in every fixed annular norm.
The inverse metric, the orthonormal frame, the connection and the curvature depend smoothly on these coefficients. Consequently
$A_{g_t}=O(t^2)$ with smooth quotient by $t^2$, by Taylor's theorem in
$t$. Alternatively, by naturality and constant metric scaling,
\[
 (A_{g_t})^\sharp(y)=R^2(A_{g_\infty})^\sharp(Ry)
\]
in the specified frames. Dividing by $t^2=R^{-2}$ and using
\eqref{eq:kelvin-background} gives the claimed limit.
The differentiated Taylor remainder gives the stated estimates on compact annuli.
No derivatives of $W$ are used.
\end{proof}

Let $h$ be a smooth metric and let $w$ be a positive $C^2$
function. Set
\[
 q=\log w,\qquad \widetilde h=w^{-2}h=e^{-2q}h.
\]
Define the endomorphisms
\[
 \cA_h[w]=\widetilde h^{-1}A_{\widetilde h},
 \qquad
 \mathfrak A_h[q]=h^{-1}A_{\widetilde h}.
\]
As above, we use their symmetric matrix representations in
the corresponding orthonormal frames.
The conformal transformation formula
\eqref{eq:kelvin-conformal-law} gives
\begin{align}
 \cA_h[w]
 &=w^2(A_h)^\sharp
   +w(\nabla_h^2w)^\sharp
   -\frac{1}{2}|\nabla_hw|_h^2I,
 \label{eq:schouten-w}\\
 \mathfrak A_h[q]
 &=(A_h)^\sharp
   +(\nabla_h^2q)^\sharp
   +(dq\otimes dq)^\sharp
   -\frac{1}{2}|dq|_h^2I,
 \label{eq:log-Schouten-form}\\
 \cA_h[e^q]
 &=e^{2q}\mathfrak A_h[q].
 \label{eq:Schouten-log-multiplicative}
\end{align}
Here $\sharp$ on the right-hand sides denotes raising one
index with $h^{-1}$.
Since $e^{2q}>0$, we have
\[
 \lambda\bigl(\cA_h[e^q]\bigr)\in\overline{\Gamma_k}
 \quad\Longleftrightarrow\quad
 \lambda\bigl(\mathfrak A_h[q]\bigr)\in\overline{\Gamma_k}.
\]

In view of the background expansion
\eqref{eq:kelvin-background}, we introduce the rescaled
endomorphism
\[
 \cM[w]=r^4\cA_{g_\infty}[w].
\]
Since $\sigma_k$ is homogeneous of degree $k$ and $r>0$,
this rescaling preserves the equation $\sigma_k=0$ and
the admissibility condition.

\subsection{Cone functions and uniform ellipticity}
The scalar defining function
\begin{equation}\label{eq:signed-garding-branch}
 \mathfrak f_k(A)=\sup\{s\in\mathbb R:A-sI\in\overline\Gamma_k\}
\end{equation}
is finite, continuous and nondecreasing with respect to matrix order.
It is positive on $\Gamma_k$, zero on $\partial\Gamma_k$ and negative outside $\overline\Gamma_k$.
For each $A$, the admissible values of $s$ form a nonempty closed half-line bounded above by the trace condition.
The definition also gives
\[
 \mathfrak f_k(A+sI)=\mathfrak f_k(A)+s,
 \qquad \mathfrak f_k(cA)=c\mathfrak f_k(A)\quad(c>0).
\]
If $\delta=\|A-B\|_{\mathrm{op}}$, then $B-\delta I\le A\le B+\delta I$.
Monotonicity gives
\begin{equation}\label{eq:kelvin-cone-lipschitz}
 |\mathfrak f_k(A)-\mathfrak f_k(B)|\le\|A-B\|_{\mathrm{op}}.
\end{equation}
The sign characterization follows from
$\Gamma_k+\overline\Gamma_k\subset\Gamma_k$ and openness of $\Gamma_k$. For $\varepsilon\in[0,1]$ define
\begin{equation}\label{eq:epsilon-concave-level-function}
 \mathcal C_0=\overline\Gamma_k,\qquad
 \mathcal C_\varepsilon=\{A\in\Gamma_k:\sigma_k(A)\ge\varepsilon\}\quad(\varepsilon>0),\qquad
 \mathfrak f_\varepsilon(X)=
      \sup\{s\in\mathbb R:X-sI\in\mathcal C_\varepsilon\}.
\end{equation}
For $\varepsilon=0$, this definition agrees with $\mathfrak f_k$ in \eqref{eq:signed-garding-branch}.
Here $\varepsilon$ denotes the level of $\sigma_k$.
The set $\mathcal C_\varepsilon$ is closed, convex and stable under addition of nonnegative matrices.
The convexity follows from the concavity of $\sigma_k^{\frac{1}{k}}$ on $\Gamma_k$ \cite{Garding1959,CNS}. The function $\mathfrak f_\varepsilon$ is finite,
concave, nondecreasing in matrix order, and satisfies
\[
 \mathfrak f_\varepsilon(X+sI)=\mathfrak f_\varepsilon(X)+s,\qquad
 |\mathfrak f_\varepsilon(X)-\mathfrak f_\varepsilon(Y)|
       \le\|X-Y\|_{\mathrm{op}}.
\]
The defining supremum is attained. Its projected matrix satisfies
\[
 A=X-\mathfrak f_\varepsilon(X)I\in\mathcal C_\varepsilon,
 \qquad \sigma_k(A)=\varepsilon.
\]
Otherwise, a further positive shift by a multiple of $I$ would be possible.
When $\varepsilon=0$, the projected matrix lies on $\partial\Gamma_k$.

\begin{lemma}[Uniform regularity of the normalized branch]
\label{lem:uniform-cell-branch-constants}
Suppose that $S\in\overline\Gamma_k$, $\sigma_k(S)=\varepsilon\in[0,1]$,
$|S|\le M$, and $T^{k-1}(S)\ge\kappa I$, where $M,\kappa>0$ are fixed.
There exist constants $r_0>0$, $0<\lambda\le\Lambda$ and $C_j>0$ such
that $\mathfrak f_\varepsilon$ is smooth on $B_{r_0}(S)$ and
\[
 \lambda I\le D\mathfrak f_\varepsilon\le\Lambda I,
 \qquad \|D^j\mathfrak f_\varepsilon\|\le C_j\quad(j\ge1).
\]
The constants depend only on $n,k,M,\kappa$ and, for $C_j$, on $j$.
For $\varepsilon=0$, we have $\mathfrak f_0=\mathfrak f_k$.
The same constants apply on a common neighborhood of any compact subset of $\partial\Gamma_k$ satisfying these bounds.
\end{lemma}
\begin{proof}
Since $S$ is on the level $\sigma_k=\varepsilon$ in $\overline\Gamma_k$,
$\mathfrak f_\varepsilon(S)=0$.
Otherwise $S-sI\in\mathcal C_\varepsilon$ for some $s>0$, contrary to the strict increase of $\sigma_k$ under positive identity shifts in $\Gamma_k$.
For $X$ near $S$, put $A=X-\mathfrak f_\varepsilon(X)I$. The Lipschitz
estimate gives
\[
 |A-S|\le(1+\sqrt n)|X-S|.
\]
Polynomial bounds for $T^{k-1}$ therefore give a fixed $r_0>0$ such that
$T^{k-1}(A)\ge\frac{\kappa}{2}I$ for $X\in B_{r_0}(S)$.
At the projected matrix, $\sigma_k(A)=\varepsilon$. Since
\[
 \frac{\partial}{\partial s}\sigma_k(X-sI)\bigg|_{s=\mathfrak f_\varepsilon(X)}
       =-\tr T^{k-1}(A)\le-\frac{n\kappa}{2},
\]
the implicit function theorem and continuity of $\mathfrak f_\varepsilon$
show that the defining function is smooth on this ball. Differentiation
gives
\begin{equation}\label{eq:epsilon-normalized-Newton}
 D\mathfrak f_\varepsilon(X)=\frac{T^{k-1}(A)}{\tr T^{k-1}(A)},\qquad
 \frac{\kappa}{2C(n,k,M+1)}I
       \le D\mathfrak f_\varepsilon(X)\le I,
\end{equation}
after decreasing $r_0$ if necessary.
Here $C(n,k,M+1)$ is an upper bound for the trace.
All derivatives of the polynomial $\sigma_k$ are bounded on the same
bounded matrix set. Repeated implicit differentiation, using the lower
bound for $\tr T^{k-1}(A)$, proves the stated derivative estimates.
\end{proof}

With $q=\log W$, the equation is exactly
\begin{equation}\label{eq:W-equation}
 \mathfrak f_k(\mathfrak A_{g_\infty}[q])=0.
\end{equation}
For this increasing-Hessian convention, if $b\in C^2$ touches $q$ at
$y_0$, the viscosity inequalities are
\begin{equation}\label{eq:kelvin-viscosity-signs}
 \begin{cases}
 \mathfrak f_k(\mathfrak A_{g_\infty}[b](y_0))\ge0,
      &\text{if $b$ touches from above},\\
 \mathfrak f_k(\mathfrak A_{g_\infty}[b](y_0))\le0,
      &\text{if $b$ touches from below}.
 \end{cases}
\end{equation}
To verify \eqref{eq:kelvin-viscosity-signs}, suppose that
$b\in C^2$ touches $q$ from above at $y_0$.
Then the positive function
\[
 r^{n-2}\exp\left(-\frac{n-2}{2}b(y)\right)
\]
touches $\bar v\circ\iota$ from below at $y_0$.
Returning to the original coordinates and multiplying by
the positive conformal factor gives a lower test function
for $v$.
Since positive scalar multiplication preserves $\Gamma_k$
and $\overline{\Gamma_k}$, the conformal Schouten formula
and the supersolution condition for $v$ give the first
inequality in \eqref{eq:kelvin-viscosity-signs}.

If $b$ touches $q$ from below at $y_0$, the same construction
gives an upper test function for $v$.
The subsolution condition then gives the second inequality
in \eqref{eq:kelvin-viscosity-signs}.

\subsection{Spherical operators and cone inequalities}
For $\mu\in\mathbb R$ and
$\phi\in C^2(\mathbb S^{n-1})$ define
\begin{equation}\label{eq:Kmu-def}
K_\mu[\phi](\theta)
=\left.r^{\mu+2}D^2\left(-|y|^{-\mu}\phi\left(\frac{y}{|y|}\right)\right)\right|_{y=r\theta}.
\end{equation}
In the radial--tangential orthonormal splitting,
\begin{equation}\label{eq:Kmu-block}
K_\mu[\phi]
=
\begin{pmatrix}
-\mu(\mu+1)\phi
&(\mu+1)(\nabla_S\phi)^T\\
(\mu+1)\nabla_S\phi
&-\nabla_S^2\phi+\mu\phi g_S
\end{pmatrix}.
\end{equation}

For $f(r,\theta)=-r^{-\mu}\phi(\theta)$, the Euclidean polar-coordinate identities give
\begin{align*}
  &D^2f(e_r,e_r)=f_{rr},\qquad D^2f(e_r,e_a)=r^{-1}\partial_r(\nabla_Sf)_a-r^{-2}(\nabla_S f)_a,\\
  &D^2f(e_a,e_b)=r^{-2}(\nabla_S^2f)_{ab}+r^{-1}f_r\delta_{ab}.
\end{align*}
Here $e_a,e_b$ are orthonormal tangent vectors to the sphere.
Substitution proves \eqref{eq:Kmu-block}.
The matrix is independent of $r$ by homogeneity.

The matrix $H_\mu=K_\mu[1]$ has eigenvalue
$-\mu(\mu+1)$ in the radial direction and eigenvalue
$\mu$ in each tangential direction. Thus
\begin{equation}\label{eq:sigmaj-Hmu}
\sigma_j(H_\mu)
=
\binom{n-1}{j-1}\mu^j
\left(\frac{n-2j}{j}-\mu\right),
\qquad 1\le j\le k.
\end{equation}
Because $\frac{n-2j}{j}$ decreases in $j$,
\begin{equation}\label{eq:Hmu-cone}
0<\mu<\alpha
\quad\Longrightarrow\quad
H_\mu\in\Gamma_k.
\end{equation}
Since $\alpha=\frac{n}{k}-2>2$, \eqref{eq:Hmu-cone} gives
\begin{equation}\label{eq:H2-interior-cell}
 H_2=K_2[1]=\operatorname{diag}(-6,2,\ldots,2)\in\Gamma_k.
\end{equation}

\begin{lemma}[Quantitative cone inequality]\label{lem:cone-angle-cell}
For $0<\nu<\alpha$, there exists $c_\nu=c_\nu(n,k,\nu)>0$ such that
\begin{equation}\label{eq:cone-angle-cell}
 T^{k-1}(A):H_\nu\ge c_\nu\tr T^{k-1}(A),
 \qquad A\in\overline\Gamma_k.
\end{equation}
\end{lemma}
\begin{proof}
Choose $c_\nu>0$ such that $H_\nu-c_\nu I\in\Gamma_k$. This choice is
uniform in the radial direction by orthogonal invariance of the cone.
For $A,B\in\Gamma_k$, G{\aa}rding's inequality \cite{Garding1959} gives
\[
 \sigma_k^{\frac{1}{k}}(A+sB)
 \ge\sigma_k^{\frac{1}{k}}(A)+s\sigma_k^{\frac{1}{k}}(B),\qquad s>0.
\]
Differentiating at $s=0$ gives $T^{k-1}(A):B\ge0$. Taking
$B=H_\nu-c_\nu I$ proves \eqref{eq:cone-angle-cell} in $\Gamma_k$.
The inequality extends to $\overline\Gamma_k$ by continuity.
\end{proof}

\begin{lemma}[Admissibility of a principal submatrix]
\label{lem:bordered-cone}
Let
\[
 S=
 \begin{pmatrix}
 a & \beta^T\\
 \beta & D
 \end{pmatrix}
 \in\Gamma_k^{(n)},
\]
where $a<0$, $\beta\in\mathbb R^{n-1}$, and
$D\in\operatorname{Sym}(n-1)$.
Then $D\in\Gamma_k^{(n-1)}$.
\end{lemma}

\begin{proof}
A direct computation gives, for $1\le j\le k$,
\begin{equation}\label{eq:bordered-j}
 \sigma_j(S)=\sigma_j(D)+a\sigma_{j-1}(D)
                 -\beta^TT^{j-2}(D)\beta,
\end{equation}
where the last term is omitted for $j=1$. Thus
$\sigma_1(D)=\sigma_1(S)-a>0$. If $D\in\Gamma_{j-1}^{(n-1)}$,
then $\sigma_{j-1}(D)>0$ and $T^{j-2}(D)>0$. Hence
\[
 \sigma_j(D)=\sigma_j(S)-a\sigma_{j-1}(D)
                 +\beta^TT^{j-2}(D)\beta>0.
\]
The result follows by induction.
\end{proof}

\begin{lemma}[Newton degeneracy on the cone boundary]\label{lem:singular-newton-face}
Let $2\le k<\frac{n}{4}$ and $A\in\overline\Gamma_k$ satisfy $\sigma_k(A)=0$. If $T^{k-1}(A)$
is singular, then
\begin{equation}\label{eq:boundary-face-PSD}
 A\ge0,\qquad \operatorname{rank}A\le k-1.
\end{equation}
\end{lemma}
\begin{proof}
Suppose that $A$ has a negative eigenvalue and write
$\lambda(A)=(-a,\mu)$ with $a>0$ and $\mu\in\mathbb R^{n-1}$.
For $1\le j\le k$,
\[
 \sigma_j(\mu)=\sigma_j(\lambda(A))+a\sigma_{j-1}(\mu)
        \ge a\sigma_{j-1}(\mu).
\]
Starting with $\sigma_0=1$, induction gives $\mu\in\Gamma_k^{(n-1)}$.
Since $\sigma_k(A)=0$, we have
\[
 a=\frac{\sigma_k(\mu)}{\sigma_{k-1}(\mu)}.
\]
The eigenvalue of $T^{k-1}(A)$ corresponding to $-a$ is
$\sigma_{k-1}(\mu)>0$.

For $2\le i\le n$, set $\rho=\mu|(i-1)$ and
$s_j=\sigma_j(\rho)$, with $s_0=1$.
Since $\mu\in\Gamma_k^{(n-1)}$, the positivity of the
Newton tensors gives
\[
 s_j=\frac{\partial\sigma_{j+1}}{\partial\mu_{i-1}}(\mu)>0,
 \qquad 1\le j\le k-1.
\]
Thus $\rho\in\Gamma_{k-1}^{(n-2)}$ and
$s_{k-1},s_{k-2}>0$.
The eigenvalue of $T^{k-1}(A)$ corresponding to
$\lambda_i(A)$ is
\[
 \begin{aligned}
 \sigma_{k-1}(\lambda(A)|i)=s_{k-1}-a s_{k-2}=\frac{s_{k-1}^2-s_{k-2}s_k}{\sigma_{k-1}(\mu)}.
 \end{aligned}
\]
If $s_k\le0$, the numerator is positive.
If $s_k>0$, then $\rho\in\Gamma_k^{(n-2)}$.
Newton's  inequality \cite[Section~2.5]{WangHessian} gives
\[
 s_{k-2}s_k
 \le
 \frac{(k-1)(n-k-1)}{k(n-k)}s_{k-1}^2
 <s_{k-1}^2.
\]
Hence this eigenvalue is positive in both cases.
It follows that $T^{k-1}(A)>0$, contradicting the
assumption that $T^{k-1}(A)$ is singular.
Therefore $A\ge0$, and $\sigma_k(A)=0$ implies
$\operatorname{rank}A\le k-1$.
\end{proof}

\begin{lemma}[Quantitative G{\aa}rding-cone separation]
\label{lem:cone-separation-corrected}
Let $H\in\Gamma_k$ be a symmetric matrix.
There exists a constant $c_H>0$, depending only on
$n$, $k$, and $H$, such that for every symmetric matrix
$A\in\partial\Gamma_k$, every $t>0$, and every
$E\in\operatorname{Sym}(n)$ satisfying
$\|E\|_{\mathrm{op}}\le c_Ht$, we have
\begin{equation}\label{eq:all-amplitude-cone-separation}
 \mathfrak f_k(A+tH+E)\ge c_Ht,
 \qquad
 \mathfrak f_k(A-tH+E)\le-c_Ht.
\end{equation}
In particular,
\[
 A+tH+E\in\Gamma_k,
 \qquad
 A-tH+E\notin\overline{\Gamma_k}.
\]
\end{lemma}

\begin{proof}
Choose $c_H>0$ such that
\[
H-3c_HI\in\Gamma_k.
\]
Since $c_HI+\frac{E}{t}$ is positive semidefinite,
$H-2c_HI+\frac{E}{t}=(H-3c_HI)+(c_HI+\frac{E}{t})\in\Gamma_k$.
Using the convex cone property gives
\[
A+tH+E-2c_HtI\in\Gamma_k,\quad
\mathfrak f_k(A+tH+E)\ge2c_Ht.
\]

For the remaining inequality, we use the
Lipschitz property and
\[
\mathfrak f_k(A-tH)\le-2c_Ht.
\]
Indeed, if
\[
A-tH+2c_HtI\in\overline\Gamma_k,
\]
adding
$t(H-2c_HI)\in\Gamma_k$
would put $A$ in $\Gamma_k$,
a contradiction. Therefore
\[
\begin{aligned}
\mathfrak f_k(A-tH+E)\le-2c_Ht+\|E\|_{\mathrm{op}}\le-c_Ht.
\end{aligned}
\]
\end{proof}

\subsection{Comparison and initial decay}
\begin{lemma}[Strict comparison with a smooth barrier]
\label{lem:smooth-strict-Kelvin-comparison}
Let $\Omega$ be a bounded domain with a smooth metric $h$, and let
$q\in C(\overline\Omega)$ be a viscosity
solution of
\[
\mathfrak f_k(\mathfrak A_h[q])=0.
\]
For $b\in C^2(\overline\Omega)$, we have
\[
\begin{aligned}
 &\mathfrak f_k(\mathfrak A_h[b])>0\ \text{in }\Omega,
 \quad b\le q\ \text{on }\partial\Omega
 \quad\Longrightarrow\quad b\le q\ \text{in }\Omega,\\
 &\mathfrak f_k(\mathfrak A_h[b])<0\ \text{in }\Omega,
 \quad q\le b\ \text{on }\partial\Omega
 \quad\Longrightarrow\quad q\le b\ \text{in }\Omega.
\end{aligned}
\]
\end{lemma}

\begin{proof}
If $b-q$ has a positive interior maximum $a$, the function $b-a$ touches $q$
from below and the supersolution inequality
gives
\[
\mathfrak f_k(\mathfrak A_h[b])\le0,
\]
a contradiction.

If $q-b$ has a positive interior maximum $a$,
the function $b+a$ touches $q$ from above,
giving
\[
\mathfrak f_k(\mathfrak A_h[b])\ge0,
\]
also a contradiction. Here adding constants
to $q$ leaves $\mathfrak A_h[q]$ unchanged.
\end{proof}

\begin{lemma}[Comparison on an exterior domain]
\label{lem:exterior-comparison-normalization}
Let $W>0$ be continuous on $\{r\ge R_0\}$, with $\log W$ a viscosity
solution of \eqref{eq:W-equation} on $\{r>R_0\}$. Suppose that
$W(r,\cdot)\to1$ uniformly as $r\to\infty$.
Let $w_-,w_+>0$ be $C^2$ functions on this end such that
$w_\pm(r,\cdot)\to1$ uniformly and
\[
 \mathfrak f_k(\mathcal A_{g_\infty}[w_-])>0,
 \qquad \mathfrak f_k(\mathcal A_{g_\infty}[w_+])<0
 \quad(r>R_0).
\]
If $w_-\le W\le w_+$ on $\{r=R_0\}$, then
\[
 w_-\le W\le w_+\qquad (r\ge R_0).
\]
Only uniform convergence to $1$ at infinity is assumed.
\end{lemma}

\begin{proof}
Fix $S>R_0$ and set
\[
 \begin{aligned}
 c_-(S)=\min\left\{
 1,\inf_{\theta}
 \frac{W(S,\theta)}{w_-(S,\theta)}
 \right\},\quad c_+(S)=\max\left\{
 1,\sup_{\theta}
 \frac{W(S,\theta)}{w_+(S,\theta)}
 \right\}.
 \end{aligned}
\]
Then $0<c_-(S)\le1\le c_+(S)$.
By definition,
\[
 c_-(S)w_-\le W\le c_+(S)w_+
 \qquad\text{on }\{r=S\}.
\]
The same inequalities hold on $\{r=R_0\}$, since
$w_-\le W\le w_+$ there and $c_-(S)\le1\le c_+(S)$.

For every positive constant $c$, we have
\[
 \mathcal A_{g_\infty}[cw]
 =c^2\mathcal A_{g_\infty}[w].
\]
By the positive homogeneity of $\mathfrak f_k$, the scaled
functions satisfy the same strict inequalities as
$w_-$ and $w_+$.
Applying \cref{lem:smooth-strict-Kelvin-comparison} to
$\log(c_-(S)w_-)$, $\log W$, and $\log(c_+(S)w_+)$
on $\{R_0<r<S\}$ gives
\[
 c_-(S)w_-\le W\le c_+(S)w_+
 \qquad (R_0\le r\le S).
\]
Since $W$ and $w_\pm$ converge uniformly to $1$ at infinity,
we have $c_\pm(S)\to1$ as $S\to\infty$.
Letting $S\to\infty$ with $r\ge R_0$ fixed, we obtain
\[
 w_-\le W\le w_+
 \qquad (r\ge R_0).
\]
\end{proof}

\begin{theorem}[Initial decay and leading-order asymptotics]
\label{thm:normalized-green-entrance-derived}
Let $2\le k<\frac{n}{2}$ and set
\[
 \alpha=\frac{n}{k}-2.
\]
Let $W$ be a positive continuous function on a Kelvin end
such that $W(r,\theta)\to1$ uniformly in $\theta$ as
$r\to\infty$.
Assume that $q=\log W$ satisfies
\eqref{eq:W-equation} in the viscosity sense and that
the smooth background metric $g_\infty$ satisfies
\[
 g_\infty-g_{\mathrm E}=O_3(r^{-2}),
 \qquad
 |(A_{g_\infty})^\sharp|\le Cr^{-j-2}
\]
for some $j>0$.
Then, for every $0<\gamma<\min\{j,\alpha\}$,
there exists a constant $C_\gamma>0$ such that
\begin{equation}\label{eq:entrance-derived-gamma}
 |W(r,\theta)-1|\le C_\gamma r^{-\gamma}
\end{equation}
for all sufficiently large $r$, uniformly in $\theta$.

Assume further that $2\le j<\alpha$ and that
\[
 (A_{g_\infty})^\sharp
 =r^{-j-2}C_j(\theta)+O_1(r^{-j-3}),
\]
where $C_j$ is a symmetric matrix field on
$\mathbb S^{n-1}$.
Let $\phi_j\in C^2(\mathbb S^{n-1})$ satisfy
\[
 K_j[\phi_j](\theta)+C_j(\theta)\in\partial\Gamma_k
 \qquad\text{for all }\theta\in\mathbb S^{n-1}.
\]
Then, for every $j<\mu<\min\{j+1,\alpha\}$,
\begin{equation}\label{eq:normalized-cell-entry-derived}
 W(r,\theta)
 =1-r^{-j}\phi_j(\theta)+O(r^{-\mu})
\end{equation}
as $r\to\infty$, uniformly in $\theta$.

In particular, if $n>4k$ and the spherical equation
for the background in \eqref{eq:kelvin-background}
admits a $C^2$ solution $\phi_2$, then the second
conclusion applies with $j=2$ and $C_j=C_0$.
No a priori $C^{1,1}$ estimate for $W$ is required.
\end{theorem}

\begin{proof}
Fix $0<\gamma<\min\{j,\alpha\}$.
For large $R_0$, set
\[
 \omega_0=\sup_{r\ge R_0,\theta}|W(r,\theta)-1|,
 \qquad
 K=1+2R_0^\gamma\omega_0.
\]
The uniform convergence of $W$ to $1$ gives
$\omega_0\to0$ as $R_0\to\infty$.
Define
\[
 w_\pm=1\pm Kr^{-\gamma}.
\]
The choice of $K$ ensures that
\[
 w_-\le W\le w_+
 \qquad\text{on }\{r=R_0\}.
\]
Moreover,
\[
 KR_0^{-\gamma}
 =R_0^{-\gamma}+2\omega_0\longrightarrow0.
\]
Thus, for sufficiently large $R_0$,
\[
 \frac{1}{2}\le w_\pm\le\frac{3}{2}
 \qquad(r\ge R_0).
\]

We next check the inequalities satisfied by $w_\pm$.
Their derivatives satisfy
\[
 |Dw_\pm|\le CKr^{-\gamma-1},
 \qquad
 |D^2w_\pm|\le CKr^{-\gamma-2}.
\]
Set $H_\gamma=K_\gamma[1]$.
By the conformal formula \eqref{eq:schouten-w}
and the estimates for the background metric, we have
\[
 \begin{aligned}
 \mathcal A_{g_\infty}[w_-]
 &=Kr^{-\gamma-2}(H_\gamma+E_-),\\
 \mathcal A_{g_\infty}[w_+]
 &=-Kr^{-\gamma-2}(H_\gamma+E_+),
 \end{aligned}
\]
where $E_\pm$ are symmetric matrices satisfying
\[
 |E_\pm|
 \le C\left(
 r^{-2}+\frac{r^{\gamma-j}}{K}+Kr^{-\gamma}
 \right).
\]
These three terms arise from the metric correction,
the background Schouten tensor, and the quadratic terms
in the conformal formula, respectively.
The constant $C$ is independent of $R_0$ and $K$.
Since $K\ge1$ and $\gamma<j$, it follows that
\[
 \sup_{r\ge R_0,\theta}|E_\pm|
 \le C\left(
 R_0^{-2}+\frac{R_0^{\gamma-j}}{K}
 +KR_0^{-\gamma}
 \right)
 \longrightarrow0
 \qquad\text{as }R_0\to\infty.
\]

Since $0<\gamma<\alpha$, we have $H_\gamma\in\Gamma_k$.
For sufficiently large $R_0$, it follows that
$H_\gamma+E_-\in\Gamma_k$.
Also, $\operatorname{tr}H_\gamma>0$, so
$-(H_\gamma+E_+)$ has negative trace and lies outside
$\overline{\Gamma_k}$.
Hence
\[
 \mathfrak f_k(\mathcal A_{g_\infty}[w_-])>0,
 \qquad
 \mathfrak f_k(\mathcal A_{g_\infty}[w_+])<0.
\]
Fix such an $R_0$ and the corresponding $K$.
Both $w_-$ and $w_+$ tend to $1$ as $r\to\infty$.
Applying \cref{lem:exterior-comparison-normalization},
we obtain
\[
 1-Kr^{-\gamma}
 \le W(r,\theta)
 \le1+Kr^{-\gamma}
 \qquad(r\ge R_0).
\]
This proves \eqref{eq:entrance-derived-gamma}
with $C_\gamma=K$.

For the second assertion, choose $0<\beta<j$.
Since $j<\alpha$, the first part gives
\[
 |W-1|\le C_\beta r^{-\beta}.
\]
Together with the assumed background expansion and the
equation for $\phi_j$, this estimate allows us to apply
\cref{lem:C11-strict-viscosity-barrier}, proved below.
We obtain \eqref{eq:normalized-cell-entry-derived}.
No derivative estimate for $W$ is used.
\end{proof}

\begin{lemma}[Leading-order asymptotics from a spherical cell]
\label{lem:C11-strict-viscosity-barrier}
Let $2\le j<\alpha$.
Suppose that the background metric $g_\infty$ satisfies
\[
 g_\infty-g_{\mathrm E}=O_3(r^{-2}),
 \qquad
 (A_{g_\infty})^\sharp
 =r^{-j-2}C(\theta)+O_1(r^{-j-3})
\]
on the Kelvin end, where $C$ is a smooth symmetric matrix
field on $\mathbb S^{n-1}$.
Let $\phi\in C^2(\mathbb S^{n-1})$ satisfy
\[
 K_j[\phi](\theta)+C(\theta)\in\partial\Gamma_k
 \qquad\text{for all }\theta\in\mathbb S^{n-1},
\]
and set $S_j=K_j[\phi]+C$.

Let $W$ be a positive continuous function on the Kelvin
end such that $\log W$ satisfies \eqref{eq:W-equation}
in the viscosity sense.
Assume that $W(r,\theta)\to1$ uniformly in $\theta$
as $r\to\infty$.
Suppose also that, for some $0<\beta<j$ and some
constant $C_\beta>0$,
\[
 |W(r,\theta)-1|\le C_\beta r^{-\beta}
\]
for all sufficiently large $r$, uniformly in $\theta$. Then, for every $j<\mu<\min\{j+1,\alpha\}$,
\begin{equation}\label{eq:quantitative-cell-realization}
 W(r,\theta)
 =1-r^{-j}\phi(\theta)+O(r^{-\mu})
\end{equation}
as $r\to\infty$, uniformly in $\theta$.
\end{lemma}

\begin{proof}
Fix such a $\mu$ and put
\[
H_\mu=K_\mu[1]\in\Gamma_k.
\]
Choose a constant
$B>C_\beta+\|\phi\|_{L^\infty}+1$
and a large radius $R_0$, to be fixed after $B$. Set
\begin{equation}\label{eq:barrier-joint-parameters}
K=BR_0^{\mu-\beta},
\qquad
t(r)=Kr^{j-\mu},
\qquad
W_\pm=1-r^{-j}\phi\pm Kr^{-\mu}.
\end{equation}
For $r\ge R_0$,
\[
Kr^{-\mu}\le BR_0^{-\beta},
\]
so $W_\pm>0$ for large $R_0$,
and the choice of $B$ gives
$W_-\le W\le W_+$ at $r=R_0$.

The exact Schouten transformation formula,
with the above background and
$\phi\in C^2$, gives
\begin{equation}\label{eq:barrier-uniform-remainder}
\begin{aligned}
 &r^{j+2}\mathcal A_{g_\infty}[W_-]=S_j+t(r)H_\mu+E_-(r,\theta),\\
 &r^{j+2}\mathcal A_{g_\infty}[W_+]=S_j-t(r)H_\mu+E_+(r,\theta),\\
 &\|E_\pm(r,\theta)\|_{\mathrm{op}}\le C\bigl(r^{-1}
 +r^{-2}(1+t(r))+r^{-j}(1+t(r))^2\bigr).
\end{aligned}
\end{equation}
The constant is independent of $R_0$
and $K$ once
\[
\sup_{r\ge R_0}|W_\pm-1|\le\frac{1}{2}.
\]
To see the orders, note that
\[
|W_\pm-1|+r|DW_\pm|+r^2|D^2W_\pm|
\le Cr^{-j}(1+t(r)).
\]
The difference between the Euclidean
and $g_\infty$ Hessians contributes
$O(r^{-2}(1+t))$, the background
Schouten remainder contributes
$O(r^{-1})$, and products of perturbations
contribute $O(r^{-j}(1+t)^2)$ after
multiplication by $r^{j+2}$.
In particular, this estimate does not
require $t(R_0)$ to be bounded.

Dividing the remainder estimate by $t(r)$ gives
\[
 \frac{\|E_\pm\|_{\mathrm{op}}}{t(r)}
 \le C\left(\frac{r^{-1}}{t(r)}+\frac{r^{-2}}{t(r)}+r^{-2}
 +\frac{r^{-j}}{t(r)}+2r^{-j}+r^{-j}t(r)\right).
\]
Since $0<\mu-j<1$ and $j\ge2$, the first, second, and fourth terms
are decreasing in $r$ and attain their maxima at $R_0$. At that radius
$t(R_0) =BR_0^{j-\beta}$. Moreover,
$r^{-j}t(r) =BR_0^{\mu-\beta}r^{-\mu}\le BR_0^{-\beta}$.
Hence, for $R_0\ge1$,
\begin{equation}\label{eq:barrier-uniform-ratio}
\begin{aligned}
 \sup_{r\ge R_0,\theta}\frac{\|E_\pm(r,\theta)\|_{\mathrm{op}}}{t(r)}
 &\le C\left(B^{-1}(R_0^{\beta-j-1}+R_0^{\beta-j-2}
 +R_0^{\beta-2j})+R_0^{-2}+2R_0^{-j}+BR_0^{-\beta}\right)\\
 &\le C_B(R_0^{\beta-j-1}+R_0^{-2}+R_0^{-\beta})\to0.
\end{aligned}
\end{equation}
The last inequality uses $0<\beta<j$ and $j\ge2$.
Choose $R_0$ so this ratio is less than
$c_{H_\mu}$.

Since $S_j\in\partial\Gamma_k$,
the quantitative cone-separation lemma gives
\[
\mathfrak f_k(
\mathcal A_{g_\infty}[W_-])>0,
\qquad
\mathfrak f_k(
\mathcal A_{g_\infty}[W_+])<0.
\]
Both barriers are positive, tend to $1$ uniformly, and satisfy the
required inner-boundary ordering. Hence
\cref{lem:exterior-comparison-normalization} gives $W_-\le W\le W_+$
throughout the exterior region. Since $K=BR_0^{\mu-\beta}$ is now fixed,
\[
 \left|W-(1-r^{-j}\phi)\right|\le Kr^{-\mu},\qquad r\ge R_0,
\]
which proves the assertion.
\end{proof}

\subsection{Rescaled operators and finite Taylor expansions}
For a smooth function on the end, we write $E=O_\ell(r^{-b}(1+\log r)^q)$ if
\[
 |D^i E(y)|\le C_i r^{-b-i}(1+\log r)^q,\qquad 0\le i\le\ell.
\]
In rescaled coordinates on each fixed annulus $A\Subset\mathbb R^n\setminus\{0\}$, this is equivalent to
\[
 \|E(R\,\cdot)\|_{C^\ell(A)}\le C_A R^{-b}(1+\log R)^q.
\]

For $t=R^{-1}$ on a fixed annulus use $g_t$ from
\cref{lem:geometric-jets}. If $w_R(y)=w(Ry)$, the exact normalized
matrix in the symmetric $g_t$ frame is
\begin{equation}\label{eq:exact-rescaled-w}
 R^4\cA_{g_\infty}[w](Ry)
 =t^{-2}\bigl(w_R^2(A_{g_t})^\sharp
       +w_R(\nabla_{g_t}^2w_R)^\sharp
       -\frac{1}{2}|\nabla_{g_t}w_R|_{g_t}^2 I\bigr).
\end{equation}
Thus $\cM[w](Ry)$ is $|y|^4$ times the right-hand side of \eqref{eq:exact-rescaled-w}.

For $q$ on the end, put $Q_R(y)=R^2q(Ry)$ and $t=R^{-1}$, and use the metric $g_t$ of \cref{lem:geometric-jets}.
Naturality of the Schouten tensor and constant metric scaling give, in the specified symmetric frames,
\begin{equation}\label{eq:normalized-first-cell-operator}
\begin{aligned}
 &\mathscr B_t[Q]=t^{-2}(A_{g_t})^\sharp+(\nabla_{g_t}^2Q)^\sharp+t^2\left((dQ\otimes dQ)^\sharp-\frac{1}{2}|dQ|_{g_t}^2I\right),\\
 &\mathscr B_t[Q_R](y)=R^4\mathfrak A_{g_\infty}[q](Ry).
\end{aligned}
\end{equation}
The second identity holds for smooth functions and their test jets. 
Consider a finite expansion of the form
\[
 w_R(y)=1+\sum_{j=2}^{J}\sum_{b=0}^{b_j}
 t^j(\log t)^b w_{jb}(y),
\]
where the coefficients $w_{jb}$ are smooth on the annulus.
Substituting this expansion into the right-hand side of
\eqref{eq:exact-rescaled-w} gives a finite expansion in powers
of $t$, with polynomial coefficients in $\log t$.
Indeed, $t^{-2}(A_{g_t})^\sharp$ is smooth at $t=0$, and
the first two derivatives of $w_R-1$ are sums of terms
of order at least $t^2$.

Taylor's theorem and the product rule show that, after
keeping terms through order $t^N$, the remainder satisfies
\[
 O\bigl(t^{N+1}(1+|\log t|)^K\bigr)
 \quad\text{in }C^{\ell,\beta}(A)
\]
for every fixed $\ell$ and $0<\beta<1$.
Here $K$ is a finite integer depending on the truncation
order. The same estimate holds for the polynomial
$\sigma_k$ of the normalized matrix.

Differentiation by $t\partial_t$ and $D_y$ preserves
this remainder estimate. Finally, under the substitution
$y\mapsto Ry$, the radial variable becomes $R|y|$, and
\[
 \log|Ry|=\log R+\log|y|.
\]

\begin{lemma}[Differentiated polynomial remainder]
\label{lem:final-finite-taylor}
Let $\Omega\Subset\mathbb R^n\setminus\{0\}$ be an annulus
and let $S\in C^2(\Omega;\operatorname{Sym}(n))$ satisfy
$\sigma_k(S)=0$.
Let $J\ge1$ be an integer, and set
\[
t=R^{-1},\qquad s=\log R,\qquad R\ge R_0>1.
\]
Suppose that
\[
B_R=S+\sum_{j=1}^J t^jB_j(s,\cdot)+E_R,
\]
where each $B_j$ is a polynomial in $s$ with coefficients
in $C^2(\Omega;\operatorname{Sym}(n))$, and
\[
\|E_R\|_{C^2(\Omega)}
\le Ct^{J+\rho}(1+s)^M
\]
for some $\rho>0$ and $M\ge0$.

Assume that all coefficients of $t^js^a$ with
$0\le j\le J$ vanish in the polynomial expansion of
\[
\sigma_k\left(S+\sum_{i=1}^Jt^iB_i(s,\cdot)\right).
\]
Then there exist constants $C>0$ and $K\ge0$ such that
\begin{equation}\label{eq:finite-taylor-remainder}
\|\sigma_k(B_R)\|_{C^2(\Omega)}
\le Ct^{\min\{J+1,J+\rho\}}(1+s)^K.
\end{equation}
The constants are independent of $R$. If $E_R$ is twice differentiable with respect to
$s=\log R$ and
\[
\left\|\frac{d^bE_R}{ds^b}\right\|_{C^2(\Omega)}
\le Ct^{J+\rho}(1+s)^M,
\qquad b=0,1,2,
\]
then \eqref{eq:finite-taylor-remainder} also holds
with $\sigma_k(B_R)$ replaced by
$\frac{d^b}{ds^b}\sigma_k(B_R)$ for $b=1,2$.
\end{lemma}

\begin{proof}
Set
\[
X_R=S+\sum_{j=1}^Jt^jB_j(s,\cdot).
\]
Since $\sigma_k$ is a polynomial of degree $k$ in
the matrix entries, $\sigma_k(X_R)$ is a polynomial
in $t$ whose coefficients are polynomials in $s$.
By assumption, all terms of order at most $J$ vanish.
Hence, for some $K_1\ge0$,
\[
\|\sigma_k(X_R)\|_{C^2(\Omega)}
\le Ct^{J+1}(1+s)^{K_1}.
\]

By the Newton tensor identity,
\[
\sigma_k(X_R+E_R)-\sigma_k(X_R)
=\int_0^1 T^{k-1}(X_R+\tau E_R):E_R\,d\tau.
\]
Since $R\ge R_0>1$, the matrices $X_R$ and $E_R$
are uniformly bounded in $C^2(\Omega)$.
The polynomial structure of $T^{k-1}$ and the
product rule give
\[
\|\sigma_k(B_R)-\sigma_k(X_R)\|_{C^2(\Omega)}
\le C\|E_R\|_{C^2(\Omega)}
\le Ct^{J+\rho}(1+s)^M.
\]
Combining these estimates gives
\[
\|\sigma_k(B_R)\|_{C^2(\Omega)}
\le C\left(
t^{J+1}(1+s)^{K_1}
+t^{J+\rho}(1+s)^M
\right).
\]
This proves \eqref{eq:finite-taylor-remainder}.

For the derivatives with respect to $s$, recall that
$t=e^{-s}$. We have
\[
 \partial_s(t^jB_j)=t^j(\partial_sB_j-jB_j),\quad 
 \partial_s^2(t^jB_j)=t^j(\partial_s^2B_j-2j\partial_sB_j+j^2B_j).
\]
Both derivatives still contain the factor $t^j$.
Thus, differentiating $\sigma_k(X_R)$ once or twice
with respect to $s$ does not change the order of the
remainder estimate.

Next, differentiate the integral identity once or twice.
The product rule and the assumed bounds for the coefficient
fields and for $E_R$, $\partial_sE_R$, and $\partial_s^2E_R$
give the same estimate for the corresponding derivatives of
$\sigma_k(B_R)-\sigma_k(X_R)$.
Combining the two estimates, we obtain
\[
 \|\partial_s^b\sigma_k(B_R)\|_{C^2(\Omega)}
 \le Ct^{\min\{J+1,J+\rho\}}(1+s)^K,
 \qquad b=1,2.
\]
\end{proof}

\section{Nonlinear spherical cells and Newton ellipticity}\label{sec:nonlinear-cell}

Throughout this section, we assume $2\le k<\frac{n}{4}$.
Let $C_0$ be the nonzero smooth symmetric matrix field defined in
\eqref{eq:C0-Weyl}. In particular,
\[
 C_0\theta=0,\qquad \tr C_0=0.
\]
For $0<\varepsilon\le1$ and $0\le t\le1$, consider the equation
\begin{equation}\label{eq:strict-cell}
 \sigma_k(S_{t,\varepsilon}[\varphi])=\varepsilon,
 \qquad S_{t,\varepsilon}[\varphi]
 :=K_2[\varphi]+tC_0\in\Gamma_k.
\end{equation}
In a radial--tangential orthonormal frame, write
\begin{equation*}
 S_{t,\varepsilon}[\varphi]=
 \begin{pmatrix}
 -6\varphi & 3(\nabla_S\varphi)^T\\
 3\nabla_S\varphi & D_\varphi
 \end{pmatrix},\qquad
 D_\varphi=-\nabla_S^2\varphi+2\varphi g_S+tC_0|_{T\mathbb S^{n-1}}.
\end{equation*}

By \eqref{eq:epsilon-concave-level-function}, equation
\eqref{eq:strict-cell} is equivalent to
\[
 \mathfrak f_\varepsilon(S_{t,\varepsilon}[\varphi])=0.
\]

Every strictly admissible solution of \eqref{eq:strict-cell} satisfies
\begin{equation}\label{eq:trace-cell}
 \sigma_1(S_{t,\varepsilon}[\varphi])
 =-\Delta_S\varphi+2(n-4)\varphi>0.
\end{equation}
If $\varphi$ has a nonpositive minimum, the left-hand side of
\eqref{eq:trace-cell} is nonpositive at that point. Hence
\[
 \varphi>0,\qquad D_\varphi\in\Gamma_k^{(n-1)},
\]
The second assertion follows from \cref{lem:bordered-cone}.

\subsection{A coercive identity for the tangential block}\label{app:shifted-cell}

Set $c=n-k$ and $D=D_\varphi$. Define
\begin{equation}\label{eq:cell-shift}
 s=\frac{6\varphi}{c}>0,\qquad B=D-sI_{n-1}.
\end{equation}

\begin{lemma}[Shifted tangential admissibility]\label{lem:shifted-cone}
Every strictly admissible solution of \eqref{eq:strict-cell} satisfies
\begin{equation}\label{eq:B-in-Gamma-k}
 B=D-\frac{6\varphi}{n-k}I_{n-1}\in\Gamma_k^{(n-1)}.
\end{equation}
\end{lemma}
\begin{proof}
Suppose that $D-\tau I_{n-1}$ first meets $\partial\Gamma_k^{(n-1)}$
for some $\tau_0\in(0,s]$. Set $E=D-\tau_0 I_{n-1}$. Then
\[
 \sigma_k(E)=0,\qquad \sigma_j(E)\ge0\quad(0\le j<k).
\]
By the translation formula
\[
 \sigma_j(E+\tau I_{n-1})=
 \sum_{r=0}^j\binom{n-1-j+r}{r}\tau^r\sigma_{j-r}(E),
\]
Since $n-1-k=c-1$, we obtain
\begin{equation}\label{eq:shift-first-exit}
 \sigma_k(D)-cs\sigma_{k-1}(D)=c\sum_{r=1}^k\binom{c+r-1}{r-1}\tau_0^{r-1}
 \left(\frac{\tau_0}{r}-s\right)\sigma_{k-r}(E)\le0.
\end{equation}
On the other hand, \eqref{eq:bordered-j} implies
\[
 \varepsilon=\sigma_k(D)-cs\sigma_{k-1}(D)
      -9(\nabla_S\varphi)^TT^{k-2}(D)\nabla_S\varphi\le0,
\]
This contradicts $\varepsilon>0$. Therefore $D-\tau I_{n-1}$
remains in $\Gamma_k^{(n-1)}$ for $0\le\tau\le s$.
\end{proof}

Applying the translation formula to $D=B+sI_{n-1}$ gives
\[
 \sigma_k(D)-cs\sigma_{k-1}(D)
 =\sigma_k(B)-\sum_{r=2}^k(r-1)
       \binom{c+r-1}{r}s^r\sigma_{k-r}(B).
\]
The bordered identity therefore yields
\begin{equation}\label{eq:general-k-shifted-cell}
 \sigma_k(B)={}\varepsilon
    +9(\nabla_S\varphi)^TT^{k-2}(B+sI_{n-1})\nabla_S\varphi+\sum_{r=2}^k(r-1)\binom{n-k+r-1}{r}s^r\sigma_{k-r}(B).
\end{equation}
All terms on the right are nonnegative. In particular,
\begin{equation}\label{eq:cell-coercive}
 \sigma_k(B)\ge\varepsilon+(k-1)\binom{n-1}{k}
             \left(\frac{6}{n-k}\right)^k\varphi^k.
\end{equation}
The estimates below use the full bordered matrix.

\subsection{A priori estimates and solvability at positive levels}

We first establish estimates for smooth strictly admissible solutions.
Unless otherwise stated, the constants are independent of $t$
and $\varepsilon$.

\medskip\noindent\textit{\bf Comparison.}
For fixed $t$, write $S[u]=K_2[u]+tC_0$. If $S[u],S[v]\in\Gamma_k$,
the convexity of $\Gamma_k$ gives
\[
 \sigma_k(S[u])-\sigma_k(S[v])=\overline T:K_2[u-v],
 \qquad
 \overline T=\int_0^1T^{k-1}((1-\tau)S[v]+\tau S[u])\,d\tau.
\]
At a positive maximum of $w=u-v$, one has
\[
 K_2[w]=wH_2+\begin{pmatrix}0&0\\0&-\nabla_S^2w\end{pmatrix},
 \qquad -\nabla_S^2w\ge0.
\]
By \eqref{eq:cone-angle-cell},
\[
 \overline T:K_2[w]\ge c_2 w\tr\overline T>0.
\]
It follows that $u\le v$ whenever
$\sigma_k(S[u])\le\sigma_k(S[v])$. Thus the strictly
admissible solution at each fixed level is unique.

\medskip\noindent\textit{\bf $C^0$ estimate.}
Set $a=t+\varepsilon^{\frac{1}{k}}$ and $M=La$.
For sufficiently large $L$,
\[
 LH_2+\frac{t}{a}C_0\in\Gamma_k,\qquad
 \sigma_k\left(LH_2+\frac{t}{a}C_0\right)\ge1,
\]
uniformly in $\theta$.
This follows from $0\le\frac{t}{a}\le1$, the boundedness of
$C_0$, and the homogeneity of $\sigma_k$.
Consequently,
\[
 \sigma_k(MH_2+tC_0)\ge a^k\ge\varepsilon.
\]
The comparison principle gives
\begin{equation}\label{eq:cell-C0}
 0<\varphi\le C\left(t+\varepsilon^{\frac{1}{k}}\right).
\end{equation}

\medskip\noindent\textit{\bf $C^1$ estimate.}
Let $Q_h=\exp(hX)\in SO(n)$, where $X$ is skew-symmetric and $\|X\|_{\mathrm{op}}\le1$.
Set
\[
 \varphi_h(\theta)=\varphi(Q_h\theta),\qquad
 C_h(\theta)=Q_h^TC_0(Q_h\theta)Q_h.
\]
Rotational covariance gives
\[
 \sigma_k(K_2[\varphi_h]+tC_h)=\varepsilon,\qquad
 \|C_h-C_0\|_{L^\infty}\le C|h|.
\]
Subtracting the equations along the segment joining the two admissible
matrices gives
\[
 \overline T:K_2[\varphi_h-\varphi]
       =-t\overline T:(C_h-C_0).
\]
Since $\overline T>0$, the absolute value of the right-hand side is at most
$Ct|h|\tr\overline T$. Applying \eqref{eq:cone-angle-cell} at a positive
maximum, and then interchanging the profiles, yields
\[
 \|\varphi_h-\varphi\|_{L^\infty}\le Ct|h|.
\]
Differentiating at $h=0$ along great-circle rotations gives
\begin{equation}\label{eq:cell-C1}
 \|\nabla_S\varphi\|_{L^\infty}\le Ct.
\end{equation}

\medskip\noindent\textit{\bf $C^2$ estimate.}
Define
\[
 m_h=\frac{\varphi_h+\varphi_{-h}}{2},\qquad
 \overline C_h=\frac{C_h+C_{-h}}{2},\qquad
 \|\overline C_h-C_0\|_{L^\infty}\le Ch^2.
\]
By concavity of $\sigma_k^{\frac{1}{k}}$,
\[
 K_2[m_h]+t\overline C_h\in\Gamma_k,\qquad
 \sigma_k^{\frac{1}{k}}(K_2[m_h]+t\overline C_h)
             \ge\varepsilon^{\frac{1}{k}}.
\]
Choose $A>0$ uniformly such that
\[
 AH_2+\frac{C_0-\overline C_h}{h^2}\in\Gamma_k
\]
for $0<|h|\le1$. Set $\Psi_h=m_h+Ath^2$. Then
\[
 K_2[\Psi_h]+tC_0=K_2[m_h]+t\overline C_h
       +th^2\left(AH_2+\frac{C_0-\overline C_h}{h^2}\right).
\]
G\aa rding's inequality shows that $\Psi_h$ is admissible and
$\sigma_k(K_2[\Psi_h]+tC_0)\ge\varepsilon$ (also when $t=0$).
Comparison gives $\varphi\le\Psi_h$, or
\[
 \varphi(Q_h\theta)+\varphi(Q_{-h}\theta)-2\varphi(\theta)
       \ge-2Ath^2.
\]
Taking $Q_h\theta$ along great circles and letting $h\to0$ gives
\begin{equation}\label{eq:cell-semiconvex}
 \nabla_S^2\varphi\ge-Ct\,g_S.
\end{equation}
Let $\lambda_1,\ldots,\lambda_{n-1}$ be the eigenvalues of
$\nabla_S^2\varphi$. By \eqref{eq:trace-cell}, we have
\[
 \lambda_i\ge-Ct,\qquad
 \sum_{i=1}^{n-1}\lambda_i<2(n-4)\varphi.
\]
Hence $\lambda_i\le2(n-4)\varphi+(n-2)Ct$. Combining this with
\eqref{eq:cell-C0} and \eqref{eq:cell-C1} gives
\begin{equation}\label{eq:cell-C2}
 \|\varphi\|_{C^2(\mathbb S^{n-1})}
       \le C(t+\varepsilon^{\frac{1}{k}}).
\end{equation}

\begin{lemma}[Uniform higher estimates]\label{lem:cell-uniform-regularity}
Let $\varphi$ range over smooth solutions of \eqref{eq:strict-cell} such that
\[
 \|\varphi\|_{C^2}\le M,\qquad
 T^{k-1}(S_{t,\varepsilon}[\varphi])\ge\kappa I
\]
with fixed $M,\kappa>0$. There exists $\gamma\in(0,1)$ such that
\[
 \|\varphi\|_{C^{\ell,\gamma}(\mathbb S^{n-1})}\le C_\ell,
 \qquad \ell\ge2,
\]
The constants are independent of $t$ and $\varepsilon$.
\end{lemma}
\begin{proof}
\emph{\bf Step 1. Uniformly elliptic extension.}
Choose $M_1$ larger than the common bound for the cell matrices.
For each realized $\varepsilon$, set
\[
 \mathcal E_\varepsilon=\left\{A\in\Gamma_k:\sigma_k(A)=\varepsilon,
 |A|\le2M_1,\ T^{k-1}(A)\ge\frac{\kappa}{2}I\right\}.
\]
The set $\mathcal E_\varepsilon$ is compact and contains the cell matrices. Define
\begin{equation}\label{eq:epsilon-concave-extension}
 \widehat{\mathfrak f}_\varepsilon(X)=
 \inf_{A\in\mathcal E_\varepsilon}
     \frac{T^{k-1}(A):(X-A)}{\tr T^{k-1}(A)}.
\end{equation}
By uniform ellipticity, there exist constants $0<\lambda_1\le\Lambda_1$ such that, for all $X$ and $P\ge0$,
\[
 \lambda_1\tr P\le
 \widehat{\mathfrak f}_\varepsilon(X+P)
 -\widehat{\mathfrak f}_\varepsilon(X)\le\Lambda_1\tr P.
\]
These constants do not depend on $\varepsilon$.

Concavity of $\mathfrak f_\varepsilon$ gives
$\mathfrak f_\varepsilon\le\widehat{\mathfrak f}_\varepsilon$.
If $X$ is sufficiently close to a realized cell matrix, the projection
$A=X-\mathfrak f_\varepsilon(X)I$ belongs to $\mathcal E_\varepsilon$
by \cref{lem:uniform-cell-branch-constants}. The corresponding supporting plane satisfies
\[
 \frac{T^{k-1}(A):(X-A)}{\tr T^{k-1}(A)}
       =\mathfrak f_\varepsilon(X).
\]
Thus the two functions agree on a common neighborhood of the
cell matrices.

\emph{\bf Step 2. Variable-coefficient estimate.}
Choose finitely many relatively compact coordinate charts on the sphere. In a smooth orthonormal frame, write
\[
 K_2[v]+tC_0=-E(x)D^2vE(x)^T+H(x,v,Dv,t).
\]
Here $E$ is an $n\times n-1$ matrix of full column rank.
Its singular values are uniformly bounded above and below by positive
constants. The function $H$ is smooth and affine in the lower-order jets. Put
\[
 H_v(x)=H(x,v(x),Dv(x),t),\qquad
 F_\varepsilon(M,x)=-\widehat{\mathfrak f}_\varepsilon
                      (-E(x)ME(x)^T+H_v(x)).
\]
The smooth solution $v=\varphi$ satisfies $F_\varepsilon(D^2v,x)=0$.
The preceding ellipticity inequalities give, for $P\ge0$,
\[
 \lambda_1\tr(EPE^T)\le F_\varepsilon(M+P,x)-F_\varepsilon(M,x)
                \le\Lambda_1\tr(EPE^T).
\]
Thus $F_\varepsilon$ is globally uniformly elliptic and convex in $M$.
The $C^2$ bound gives $\|H_v\|_{C^{0,1}}\le C$. Since the extension is
uniformly Lipschitz in matrices and its supporting matrices are bounded,
\[
 |F_\varepsilon(0,x)|\le C,\qquad
 |F_\varepsilon(M,x)-F_\varepsilon(M,y)|
       \le C(1+|M|)|x-y|.
\]

We next establish the centered oscillation estimate.
Fix $x_0$ and put $M_0=D^2v(x_0)$. Define
\[
 \begin{aligned}
 &G(M,x)=F_\varepsilon(M_0+M,x)-F_\varepsilon(M_0,x),\\
 &f(x)=-F_\varepsilon(M_0,x),\\
 &u(x)=v(x)-\frac{1}{2}(x-x_0)^TM_0(x-x_0).
 \end{aligned}
\]
Then $G(D^2u,x)=f(x)$, $G(0,x)=0$, $f(x_0)=0$, and
$\|f\|_{C^{0,1}}\le C$. For $|M|\le a$ and $x$ in a fixed small ball
about $x_0$, the matrices
\[
 -E(x)(M_0+M)E(x)^T+H_v(x)
\]
lie in the common smooth neighborhood of the realized matrix at $x_0$.
The constants $a$ and the ball radius are independent of $x_0$
and $\varepsilon$, by the Lipschitz bounds for $E$ and $H_v$
and the bound on $M_0$. The first two matrix derivatives in
\cref{lem:uniform-cell-branch-constants} therefore yield
\[
 \|D_MF_\varepsilon(M_0+M,x)-D_MF_\varepsilon(M_0+M,y)\|
       \le C|x-y|\quad(|M|\le a).
\]
Integrating along the segment $\tau M$, $0\le\tau\le1$, gives
the estimate for
$|M|\le a$. For $|M|>a$, use the preceding global bound and
$1+|M|\le(1+a^{-1})|M|$. Thus
\begin{equation}\label{eq:strong-cell-oscillation}
 \sup_{M\ne0}\frac{|G(M,x)-G(M,y)|}{|M|}\le C|x-y|
\end{equation}
on that fixed ball, uniformly in $x_0$ and $\varepsilon$.

Choose a fixed coordinate radius $\rho>0$, and define
\[
 u_\rho(z)=\rho^{-2}u(x_0+\rho z),\quad
 G_\rho(M,z)=G(M,x_0+\rho z),\quad f_\rho(z)=f(x_0+\rho z).
\]
The centered normalization is $G_\rho(0,0)=f_\rho(0)=0$.
For every $N\in\operatorname{Sym}(n-1)$ with $G_\rho(N,0)=0$,
set $G_N(M)=G_\rho(M+N,0)$. Then $G_N(0)=0$, and $G_N$ is convex
and uniformly elliptic with the same constants. For any continuous
boundary datum $w_0$, the problem
\[
 G_N(D^2w)=0\quad\text{in }B_1,\qquad
 w=w_0\quad\text{on }\partial B_1
\]
has a continuous viscosity solution by the Dirichlet theory for
uniformly elliptic operators. The constant-coefficient Evans--Krylov
estimate \cite{Evans1982,Krylov1983} yields $w\in C^2(B_1)$ and
\[
 \|w\|_{C^{2,\bar\alpha}(B_{\frac{1}{2}})}
       \le C_e\|w\|_{L^\infty(B_1)},
\]
where $\bar\alpha\in(0,1)$ and $C_e$ depend only on the dimension
and the ellipticity constants. They are independent of $N$,
$\varepsilon$ and $x_0$. See \cite[Theorem 6.6 and Chapter 9]{CaffarelliCabre}. This verifies
the frozen-equation hypothesis of \cite[Theorem 3.5]{TosattiEtAl}.

Fix $0<\gamma<\bar\alpha$.
Choose $\rho>0$ sufficiently small that the preceding
estimates hold on $B_\rho(x_0)$.
This choice is independent of $x_0$, $t$, and $\varepsilon$.
Set
\[
 b_\rho(z)=\sup_{M\ne0}
 \frac{|G_\rho(M,z)-G_\rho(M,0)|}{|M|}.
\]
By \eqref{eq:strong-cell-oscillation} and the Lipschitz
bound for $f$, together with $f(x_0)=0$, we have
\[
 b_\rho(z)+|f_\rho(z)|\le C\rho|z|.
\]
Hence, for $0<r\le1$,
\[
 \begin{aligned}
 &\left(
 \frac{1}{r^{n-1}}
 \int_{B_r}b_\rho(z)^{n-1}\,dz
 \right)^{\frac{1}{n-1}}
 +\left(
 \frac{1}{r^{n-1}}
 \int_{B_r}|f_\rho(z)|^{n-1}\,dz
 \right)^{\frac{1}{n-1}}\le C\rho r\le C\rho r^\gamma.
 \end{aligned}
\]
Since $G_\rho(0,z)=0$, we also have
\[
 \sup_M
 \frac{|G_\rho(M,z)-G_\rho(M,0)|}{1+|M|}
 \le b_\rho(z).
\]

Together with the estimate for the constant-coefficient
equation established above, these bounds verify the
hypotheses of the pointwise $C^{2,\gamma}$ estimate in
\cite[Theorem 3]{Caffarelli1989}, applied in dimension $n-1$.
See also \cite[Theorem 8.1]{CaffarelliCabre} and
\cite[Theorem 3.5]{TosattiEtAl}.
Since $\rho$ is fixed and
$\|u_\rho\|_{L^\infty(B_1)}\le C\rho^{-2}$,
the resulting estimates are uniform in $x_0$, $t$,
and $\varepsilon$.

Returning to the original coordinates and adding back
the quadratic term in the definition of $u$, we obtain
constants $C>0$ and $r_*>0$ such that, for each $x_0$,
there is a quadratic polynomial $P_{x_0}$ satisfying
\[
 \|v-P_{x_0}\|_{L^\infty(B_r(x_0))}
 \le Cr^{2+\gamma},
 \qquad 0<r\le r_*.
\]
The coefficients of $P_{x_0}$ are uniformly bounded,
and the constants are independent of $x_0$, $t$,
and $\varepsilon$.
Comparing these polynomials on overlapping balls gives
a uniform H\"older bound for $D^2v$.
A finite covering of the sphere therefore yields
\[
 \|v\|_{C^{2,\gamma}(\mathbb S^{n-1})}\le C.
\]
This argument uses the $C^2$ bound established above.
No uniform modulus of continuity for $D^2v$ is assumed.

\emph{\bf Step 3. Higher regularity.}
Return to the smooth equation $\mathfrak f_\varepsilon(S[v])=0$.
Its linearization has uniformly elliptic principal part (with sign
reversed) by \eqref{eq:epsilon-normalized-Newton}. Write it locally as
$\mathcal L_v$ and denote the smooth normalized operator by
$\mathcal F(D^2v,Dv,v,x)$. Differentiation gives
\[
 \mathcal L_v(\partial_a v)=-\mathcal F_{x_a}(D^2v,Dv,v,x).
\]
The coefficients and right-hand side have uniform $C^{0,\gamma}$ bounds
by the $C^{2,\gamma}$ estimate and
\cref{lem:uniform-cell-branch-constants}. Linear Schauder estimates \cite[Chapter~6]{GilbargTrudinger} give
$\|v\|_{C^{3,\gamma}}\le C$. More generally, differentiating $j$ times,
\[
 \mathcal L_v(D^jv)=G_j,
\]
where the terms in $G_j$ are products of derivatives of the normalized
operator and derivatives of $v$ of order at most $j+1$. The operator derivatives are uniformly bounded on the cell matrices.
The $C^{j+1,\gamma}$ bound therefore controls $G_j$ in
$C^{0,\gamma}$. Hence, inductively,
\[
 \|v\|_{C^{j+1,\gamma}}\le C_j
 \quad\Longrightarrow\quad
 \|v\|_{C^{j+2,\gamma}}\le C_{j+1}.
\]
The proof only differentiates the smooth normalized equation.
\end{proof}

\medskip\noindent\textit{\bf Continuity method.}
Fix $\varepsilon>0$, and let $\mathcal T_\varepsilon\subset[0,1]$ be the
set of parameters for which \eqref{eq:strict-cell} has a smooth admissible
solution. At $t=0$, the constant
\[
 \varphi_{0,\varepsilon}=
       \left(\frac{\varepsilon}{\sigma_k(H_2)}\right)^{\frac{1}{k}}
\]
is a solution. At a smooth strict solution the linearization is
\begin{equation}\label{eq:cell-linearization}
 \mathcal Lw=T^{k-1}(S):K_2[w].
\end{equation}
Its principal part is $-T^{k-1}(S)|_{T\mathbb S^{n-1}}:\nabla_S^2w$,
and its zeroth-order coefficient is positive by
\eqref{eq:cone-angle-cell}. The maximum principle then gives
$\ker\mathcal L=\{0\}$. The operator
$\mathcal L:C^{2,\beta}(\mathbb S^{n-1})\to C^{0,\beta}(\mathbb S^{n-1})$,
$0<\beta<1$, is Fredholm of
index zero (by elliptic homotopy to $-\Delta_S+1$) \cite[Section~8.3]{Grubb2009}. Hence it is an isomorphism. The implicit function theorem and elliptic bootstrapping
prove openness of $\mathcal T_\varepsilon$.

To prove closedness, Newton--Maclaurin inequality \cite[Section~2.5]{WangHessian}  gives
\[
 \left(\frac{\sigma_j(S)}{C_n^j}\right)^{\frac1j}
 \ge\left(\frac{\varepsilon}{C_n^k}\right)^{\frac{1}{k}},
 \qquad 1\le j<k.
\]
Together with \eqref{eq:cell-C2}, this places the matrices in a compact
subset of $\Gamma_k$ for fixed $\varepsilon$. In particular, there is
$\kappa_\varepsilon>0$, independent of $t$, with
$T^{k-1}(S)\ge\kappa_\varepsilon I$. By
\cref{lem:cell-uniform-regularity}, the solutions along a continuation
sequence have uniform higher estimates. The limit is smooth, strictly admissible and satisfies the equation. Thus $\mathcal T_\varepsilon$
is closed, so
\[
 \mathcal T_\varepsilon=[0,1].
\]
Uniqueness follows from comparison.

\subsection{The degenerate limit and Newton nondegeneracy}
Write $\varphi_\varepsilon=\varphi_{1,\varepsilon}$.
Let $\varepsilon_j\downarrow0$.
By the uniform $C^2$ bound in \eqref{eq:cell-C2},
after passing to a subsequence, we have
\[
 \varphi_{\varepsilon_j}\longrightarrow\varphi_2
 \quad\text{in }C^{1,\beta}(\mathbb S^{n-1})
 \quad\text{for every }0<\beta<1,
\]
where $\varphi_2\in C^{1,1}(\mathbb S^{n-1})$.
Moreover,
\[
 \nabla_S^2\varphi_{\varepsilon_j}
 \stackrel{*}{\rightharpoonup}
 \nabla_S^2\varphi_2
 \quad\text{in }L^\infty(\mathbb S^{n-1}).
\]
Since $\varphi_\varepsilon\ge0$, we have $\varphi_2\ge0$.

For each $j$, the matrix field
$K_2[\varphi_{\varepsilon_j}]+C_0$ takes values in
$\Gamma_k$.
The closed convex cone $\overline{\Gamma_k}$ can be
characterized by linear inequalities.
Multiplying each such inequality by a nonnegative smooth
test function, integrating over the sphere, and passing
to the limit, we obtain
\[
 K_2[\varphi_2]+C_0\in\overline{\Gamma_k}
 \quad\text{almost everywhere on }\mathbb S^{n-1}.
\]

Suppose that $\varphi_2\equiv0$.
Then $C_0\in\overline{\Gamma_k}$ everywhere by continuity.
Since $k\ge2$ and $\operatorname{tr}C_0=0$,
\[
 0\le\sigma_2(C_0)
 =\frac{1}{2}
 \left((\operatorname{tr}C_0)^2-|C_0|^2\right)
 =-\frac{1}{2}|C_0|^2.
\]
Thus $C_0\equiv0$, contrary to the assumption.
Hence $\varphi_2\not\equiv0$.

Passing to the limit in \eqref{eq:trace-cell} gives
\[
 -\Delta_S\varphi_2+2(n-4)\varphi_2\ge0
 \quad\text{in the distributional sense}.
\]
The strong maximum principle for weak supersolutions \cite[Chapter~8]{GilbargTrudinger}
therefore gives $\varphi_2>0$ on $\mathbb S^{n-1}$.
Since the sphere is compact,
\begin{equation}\label{eq:phi2-positive}
 \min_{\mathbb S^{n-1}}\varphi_2>0.
\end{equation}
This argument applies to every subsequential limit.
We will pass to the limit in the nonlinear equation
after establishing further regularity.

We claim that there exists $c_0>0$ such that, for all
sufficiently small $\varepsilon>0$,
\begin{equation}\label{eq:newton-uniform-limit}
 T^{k-1}(S_{1,\varepsilon}[\varphi_\varepsilon])
 \ge c_0I.
\end{equation}
Suppose otherwise. Then there are $\varepsilon_j\downarrow0$
and $\theta_j\in\mathbb S^{n-1}$ such that the smallest
eigenvalue of
$T^{k-1}(S_{1,\varepsilon_j}[\varphi_{\varepsilon_j}](\theta_j))$
tends to zero.
By \eqref{eq:cell-C2}, after passing to a subsequence, we have
\[
 \begin{aligned}
 \theta_j\to\theta_\infty,\qquad
 S_{1,\varepsilon_j}[\varphi_{\varepsilon_j}](\theta_j)
 \to S_\infty,\quad \varphi_{\varepsilon_j}\to\varphi_2
 \quad\text{in }C^1(\mathbb S^{n-1}).
 \end{aligned}
\]
It follows that
\[
 S_\infty\in\overline\Gamma_k,\qquad
 \sigma_k(S_\infty)=0,
\]
and $T^{k-1}(S_\infty)$ is singular.
By \cref{lem:singular-newton-face}, we have $S_\infty\ge0$.

On the other hand, passing to the limit in the radial
component gives
\[
 \theta_\infty^T S_\infty\theta_\infty
 =-6\varphi_2(\theta_\infty)<0,
\]
where the last inequality follows from \eqref{eq:phi2-positive}.
This contradicts $S_\infty\ge0$ and proves
\eqref{eq:newton-uniform-limit}.

Applying \cref{lem:cell-uniform-regularity} with this Newton bound yields
\[
 \|\varphi_\varepsilon\|_{C^{\ell,\gamma}(\mathbb S^{n-1})}
       \le C_\ell,\qquad \ell\ge2,
\]
uniformly as $\varepsilon\downarrow0$. A diagonal subsequence therefore
converges to a smooth positive function $\varphi_2$ in every $C^\ell$.
Passing to the limit in the equation gives
\[
 S_4=K_2[\varphi_2]+C_0\in\partial\Gamma_k.
\]
By \eqref{eq:newton-uniform-limit},
\begin{equation}\label{eq:newton-positive-proof}
 T^{k-1}(S_4)\ge c_0I>0.
\end{equation}
In particular,
$\tr T^{k-1}(S_4)=(n-k+1)\sigma_{k-1}(S_4)>0$.
The Newton--Maclaurin inequalities give $\sigma_j(S_4)>0$ for every $1\le j<k$.

Finally, let $\varphi_2,\widetilde\varphi_2$ be two smooth cells. If
$w=\varphi_2-\widetilde\varphi_2$ has a positive maximum, then at that
point
\[
 S_4-\widetilde S_4=wH_2+
        \begin{pmatrix}0&0\\0&-\nabla_S^2w\end{pmatrix}\in\Gamma_k.
\]
Since $\widetilde S_4\in\partial\Gamma_k$ and
$\Gamma_k+\overline\Gamma_k\subset\Gamma_k$, this implies
$S_4\in\Gamma_k$, a contradiction. Interchanging the cells gives
$\varphi_2=\widetilde\varphi_2$. By uniqueness, the full family converges as $\varepsilon\downarrow0$.
This proves Theorem~\ref{thm:first-cell}.

\section{Indicial spectrum and adjoint identities}\label{sec:indicial-parametrix}
Set $d=4(k-1)$ and define
\[
 N(\theta)=T^{k-1}(S_4(\theta)),\qquad
 N_\infty(y)=r^{-d}N(\theta),\qquad
 \cL_\infty u=N_\infty:D^2u.
\]
By \eqref{eq:newton-positive-proof}, $N\ge c_0I$. With respect to the radial and tangential directions, write
\[
 N=\begin{pmatrix}a&V^T\\ V&N_T\end{pmatrix},
 \qquad a\ge c_0,\quad N_T\ge c_0 g_S.
\]
By \eqref{eq:Kmu-block}, the indicial operator is
\begin{equation}\label{eq:Lmu-high}
 L_\mu\psi=-N_T:\nabla_S^2\psi+2(\mu+1)V\cdot\nabla_S\psi
 +\mu[\operatorname{tr}_{g_S}N_T-(\mu+1)a]\psi.
\end{equation}
In particular,
\[
 \cL_\infty(-r^{-\mu}\psi)=r^{-\mu-d-2}L_\mu\psi.
\]
The Euclidean divergence of $N_\infty$ is
\begin{equation}\label{eq:defect-polar}
\begin{aligned}
 &\operatorname{div}_{\mathrm E}N_\infty
 =r^{-d-1}(\mathfrak d_r e_r+\mathfrak d_T),\\
 &\mathfrak d_r=\operatorname{div}_S V+(n-1-d)a-\operatorname{tr}_{g_S}N_T,\\
 &\mathfrak d_T=\operatorname{div}_S N_T+(n-d)V.
\end{aligned}
\end{equation}
To compute the divergence, choose a tangential orthonormal frame that is geodesic on the sphere at the point under consideration. Then
\[
 D_{e_r}e_a=0,\quad D_{e_a}e_r=r^{-1}e_a,
 \quad D_{e_a}e_b=-r^{-1}\delta_{ab}e_r.
\]
The radial and tangential components are
\begin{align*}
 r^{d+1}(\operatorname{div}_{\mathrm E}N_\infty)_r
 &=-da+\operatorname{div}_S V+(n-1)a-\operatorname{tr}_{g_S}N_T,\\
 r^{d+1}(\operatorname{div}_{\mathrm E}N_\infty)_T
 &=-dV+\operatorname{div}_S N_T+(n-1)V+V.
\end{align*}
This proves \eqref{eq:defect-polar}.

Set
\(
\mathfrak m=n-d-2=n-4k+2.
\)
Integrating by parts on $\mathbb S^{n-1}$, we obtain the formal adjoint
\begin{align*}
L_\mu^*\psi={}&-N_T^{ab}(\nabla_S^2)_{ab}\psi
-2\bigl(\operatorname{div}_SN_T+(\mu+1)V\bigr)\cdot\nabla_S\psi\\
&+\Bigl[-\operatorname{div}_S\operatorname{div}_SN_T
-2(\mu+1)\operatorname{div}_SV+\mu\bigl\{\operatorname{tr}_{g_S}N_T-(\mu+1)a\bigr\}\Bigr]\psi.
\end{align*}
Here $\operatorname{div}_S\operatorname{div}_SN_T$ denotes
$\nabla_a\nabla_bN_T^{ab}$, with the order of differentiation
given by the integration by parts. We do not assume that $N_\infty$
is divergence-free. Set
$\nu=\mathfrak m-\mu$.  The polar divergence identities
\eqref{eq:defect-polar} are equivalent to
\[
\operatorname{div}_SN_T
=\mathfrak d_T-(\mathfrak m+2)V,
\qquad
\operatorname{tr}_{g_S}N_T
=\operatorname{div}_SV+(\mathfrak m+1)a-\mathfrak d_r.
\]
The first-order term of $L_\mu^*-L_\nu$ is
\[
 -2\bigl(\operatorname{div}_SN_T+(\mu+\nu+2)V\bigr)
 =-2\mathfrak d_T.
\]
The zeroth-order term is
\begin{align*}
-\operatorname{div}_S\operatorname{div}_SN_T-2(\mu+1)\operatorname{div}_SV+(\mu-\nu)\bigl(\operatorname{tr}_{g_S}N_T-(\mathfrak m+1)a\bigr)=-\operatorname{div}_S\mathfrak d_T+(\mathfrak m-2\mu)\mathfrak d_r.
\end{align*}
It follows that,
\begin{equation}\label{eq:modified-adjoint}
\begin{aligned}
 L_\mu^*\psi=L_{\mathfrak m-\mu}\psi-2\mathfrak d_T\cdot\nabla_S\psi+\bigl[-\operatorname{div}_S\mathfrak d_T+(\mathfrak m-2\mu)\mathfrak d_r\bigr]\psi.
\end{aligned}
\end{equation}
For $k=2$, homogeneity gives
\[
 N_\infty=T^1(D^2u_0+\widehat C)
 =\Delta u_0 I-D^2u_0-\widehat C,
 \qquad u_0=-r^{-2}\varphi_2.
\]
Since $\widehat C$ is trace-free and divergence-free by
\cref{lem:geometric-jets}, $\operatorname{div}_{\mathrm E}N_\infty=0$.
Hence $L_\mu^*=L_{n-6-\mu}$, as in Deng--Lu \cite{DengLu2026}.
For $k\ge3$, the additional terms in
\eqref{eq:modified-adjoint} need not vanish.

\subsection{The principal-eigenvalue curve}

Fix $\mu\in\mathbb R$ and $0<\beta<1$.
Consider
\[
 L_\mu:C^{2,\beta}(\mathbb S^{n-1})
 \longrightarrow C^{0,\beta}(\mathbb S^{n-1}).
\]
Its second-order part is $-N_T:\nabla_S^2$, where
$N_T\ge c_0g_S$.
Hence
\[
 (1-t)L_\mu+t(-\Delta_S+1),
 \qquad 0\le t\le1,
\]
is a continuous family of elliptic operators.
The Fredholm index is constant along this family \cite[Section~8.3]{Grubb2009}.
Since $-\Delta_S+1$ is invertible, we obtain
\begin{equation}\label{eq:Lmu-index-zero}
 \operatorname{ind}L_\mu=0.
\end{equation}

For each fixed $\mu\in\mathbb R$, choose $c>0$ so that the
zeroth-order coefficient of $L_\mu+c$ is positive.
The maximum principle gives
\[
 \ker(L_\mu+c)=\{0\}.
\]
Since $L_\mu+c$ has index zero, it is invertible.
The maximum principle and the $W^{2,p}$ estimates
\cite[Theorem~9.11]{GilbargTrudinger}, with $p>n-1$,
show that its inverse extends by approximation to a bounded
operator from $C(\mathbb S^{n-1})$ to
$W^{2,p}(\mathbb S^{n-1})$.
By the compact Sobolev embedding
\cite[Theorem~7.26]{GilbargTrudinger},
$(L_\mu+c)^{-1}$ is compact on $C(\mathbb S^{n-1})$.
The strong maximum principle also gives
\[
 (L_\mu+c)^{-1}f>0
 \qquad\text{if }f\ge0\text{ and }f\not\equiv0.
\]

Let $\rho_\mu$ denote the spectral radius of
$(L_\mu+c)^{-1}$.
The Krein--Rutman theorem \cite{Schaefer} implies that
$\rho_\mu>0$ is an algebraically simple eigenvalue with
a positive eigenfunction.
The adjoint of $(L_\mu+c)^{-1}$ has a nonzero nonnegative
eigenmeasure for the same eigenvalue.
Set
\[
 \lambda(\mu)=\frac{1}{\rho_\mu}-c.
\]
The eigenmeasure satisfies the eigenvalue equation for
the formal adjoint $L_\mu^*$ in the distributional sense.
By elliptic regularity \cite[Section~7.4]{Grubb2009},
the eigenfunction is smooth and the eigenmeasure has a
smooth density.
This density is strictly positive by the Harnack inequality
\cite[Theorem~8.20]{GilbargTrudinger}.
Thus $\lambda(\mu)$ is an algebraically simple eigenvalue
of $L_\mu$, and there are smooth positive functions
$\psi_\mu$ and $\psi_\mu^\dagger$ such that
\[
 L_\mu\psi_\mu=\lambda(\mu)\psi_\mu,
 \qquad
 L_\mu^*\psi_\mu^\dagger
 =\lambda(\mu)\psi_\mu^\dagger.
\]
We call $\lambda(\mu)$ the principal eigenvalue of
$L_\mu$, as in \cite{BNV}. Normalize $\psi_\mu$ by
\[
 \int_{\mathbb S^{n-1}}\psi_\mu\,d\theta=1.
\]
Since the coefficients of $L_\mu$ depend polynomially on
$\mu$, we can apply the implicit function theorem to
the eigenvalue equation and the normalization condition.
The linearization with respect to $(\psi,\lambda)$ is
\[
 (w,\ell)\longmapsto
 \left(
 (L_\mu-\lambda(\mu))w-\ell\psi_\mu,
 \int_{\mathbb S^{n-1}}w\,d\theta
 \right).
\]
To invert this map, integration of the first component
against $\psi_\mu^\dagger$ determines $\ell$, since
\[
 \int_{\mathbb S^{n-1}}
 \psi_\mu\psi_\mu^\dagger\,d\theta>0.
\]
The Fredholm alternative then gives a solution $w$,
which is unique up to a multiple of $\psi_\mu$.
The second component determines this multiple.
Hence the linearized map is invertible.
The implicit function theorem now shows that
$\lambda(\mu)$ and $\psi_\mu$ depend smoothly on $\mu$.
By uniqueness of the normalized positive eigenfunction,
the local solutions agree on overlapping parameter intervals.

If $\phi\in C^{2,\beta}(\mathbb S^{n-1})$ is positive and
$L_\mu\phi\ge b\phi$, integration against $\psi_\mu^\dagger$ gives
\[
 (\lambda(\mu)-b)\int_{\mathbb S^{n-1}}\phi\psi_\mu^\dagger\,d\theta\ge0.
\]
Taking $\phi=\psi_\mu$ gives
\begin{equation}\label{eq:principal-characterization}
 \lambda(\mu)=\sup\bigl\{b\in\mathbb R:\ \exists\phi\in C^{2,\beta},\ \phi>0,\ L_\mu\phi\ge b\phi\bigr\}.
\end{equation}

For $0<\mu<\alpha$, we have $H_\mu\in\Gamma_k$. Hence
\begin{equation}\label{eq:c-mu-positive}
N:H_\mu>0.
\end{equation}
By \eqref{eq:principal-characterization}, then we have 
\[
 \lambda(\mu)\ge\min_{\mathbb S^{n-1}}L_\mu1
 =\min_{\mathbb S^{n-1}}N:H_\mu>0\qquad(0<\mu<\alpha).
\]
Also $L_0 1=0$, so $\lambda(0)=0$. For $\psi=e^h$, put $q=\mu+1$ and
$Z=(q,-\nabla_S h)^T$. Then
\begin{equation}\label{eq:log-Lmu}
\frac{L_\mu(e^h)}{e^h}
=-N_T:\nabla_S^2h
-Z^TNZ
+q(a+\operatorname{tr}_{g_S}N_T)-\operatorname{tr}_{g_S}N_T.
\end{equation}

\begin{lemma}[Uniform strict concavity of the principal curve]\label{lem:strict-concavity-principal}
Let $\mu_0,\mu_1\in\mathbb R$ and $0\le t\le1$. Set
$\mu_t=(1-t)\mu_0+t\mu_1$. Then
\begin{equation}\label{eq:lambda-strict-concavity}
\lambda(\mu_t)
\ge
(1-t)\lambda(\mu_0)+t\lambda(\mu_1)
+c_0t(1-t)(\mu_1-\mu_0)^2.
\end{equation}
\end{lemma}

\begin{proof}
Let $\psi_i=e^{h_i}$ be positive principal eigenfunctions of
$L_{\mu_i}$, $i=0,1$. Set
\[
 h_t=(1-t)h_0+th_1,\qquad Z_i=\binom{\mu_i+1}{-\nabla_S h_i}.
\]
The vector $Z_t=(1-t)Z_0+tZ_1$ satisfies
\[
 -Z_t^TNZ_t={}-(1-t)Z_0^TNZ_0-tZ_1^TNZ_1+t(1-t)(Z_1-Z_0)^TN(Z_1-Z_0).
\]
All other terms in \eqref{eq:log-Lmu} are affine in $(\mu,h)$.
Since $N\ge c_0 I$,
\begin{align*}
 \frac{L_{\mu_t}(e^{h_t})}{e^{h_t}}\ge(1-t)\lambda(\mu_0)+t\lambda(\mu_1)+c_0t(1-t)\bigl((\mu_1-\mu_0)^2+|\nabla_S(h_1-h_0)|^2\bigr).
\end{align*}
The result follows from \eqref{eq:principal-characterization}.
\end{proof}
Let $\theta_\mu$ be a minimum point of $\psi_\mu$. At this point,
$\nabla_S\psi_\mu=0$ and $\nabla_S^2\psi_\mu\ge0$.
Writing $T=\operatorname{tr}_{g_S}N_T$, the eigenvalue equation gives
\[
\lambda(\mu)\le\mu\bigl(T(\theta_\mu)-(\mu+1)a(\theta_\mu)\bigr)
\le -c_0\mu^2+C|\mu|+C.
\]
Thus $\lambda(\mu)\to-\infty$ as $\mu\to+\infty$.
Since $\lambda(0)=0$ and $\lambda(\mu)>0$ for $0<\mu<\alpha$,
the strict concavity and continuity of $\lambda$ give a unique
positive zero $\mu_*\ge\alpha$. Moreover,
$\lambda(\mu)>0$ for $0<\mu<\mu_*$ and
$\lambda(\mu)<0$ for $\mu>\mu_*$.

For $0<\mu<\mu_*$, if $L_\mu u=0$, write $u=\psi_\mu w$. Then
\[
 \begin{aligned}
 0={}-N_T:\nabla_S^2w+\lambda(\mu)w+\bigl(2(\mu+1)V-2N_T\nabla_S\log\psi_\mu\bigr)\cdot\nabla_Sw.
\end{aligned}
\]
Since $\lambda(\mu)>0$, the maximum principle gives $w=0$. By
\eqref{eq:Lmu-index-zero}, $L_\mu$ is an isomorphism.

At $\mu=\mu_*$, the kernels of $L_{\mu_*}$ and $L_{\mu_*}^*$
are one-dimensional and generated by positive functions. We choose
the normalization
\begin{equation}\label{eq:adjoint-normalization}
\int_{\mathbb S^{n-1}}\psi_*\,d\theta=1,\qquad
\langle\psi_*^\dagger,\psi_*\rangle_{L^2(\mathbb S^{n-1})}=1.
\end{equation}
Differentiating $L_\mu\psi_\mu=\lambda(\mu)\psi_\mu$
with respect to $\mu$ at $\mu=\mu_*$ gives
\[
 L_{\mu_*}'\psi_*+L_{\mu_*}\left.\partial_\mu\psi_\mu\right|_{\mu_*}
 =\lambda'(\mu_*)\psi_*.
\]
Taking the $L^2$ inner product with $\psi_*^\dagger$ and using
$L_{\mu_*}^*\psi_*^\dagger=0$, we obtain
\begin{equation}\label{eq:tau-derivative}
\tau_*:=\langle\psi_*^\dagger,L_{\mu_*}'\psi_*\rangle
=\lambda'(\mu_*)<0.
\end{equation}
Indeed, \eqref{eq:lambda-strict-concavity} and $\lambda(0)=\lambda(\mu_*)=0$ give
\[
 \lambda(\mu_*-h)\ge c_0h(\mu_*-h)\qquad(0<h<\mu_*).
\]
It follows that
\[
 \lambda'(\mu_*)=\lim_{h\downarrow0}\frac{-\lambda(\mu_*-h)}{h}
 \le-c_0\mu_*<0.
\]

Finally, if
\begin{equation}\label{eq:Bk-cancellation-sufficient}
\mathcal B_k=\operatorname{div}_S\mathfrak d_T+\mathfrak m\mathfrak d_r\equiv0,
\end{equation}
then the modified adjoint identity gives $L_{\mathfrak m}^*1=0$.  Pairing $L_{\mathfrak m}^*1=0$ with $\psi_{\mathfrak m}>0$ yields $\lambda(\mathfrak m)\int\psi_{\mathfrak m}\,d\theta=0$. Since $n>4k$, $\mathfrak m>0$.  Uniqueness of the positive principal indicial root therefore yields
\[
\mu_*=\mathfrak m.
\]
Thus \eqref{eq:Bk-cancellation-sufficient} is sufficient for
$\mu_*=\mathfrak m$. The converse need not hold. In particular,
$\mu_*=\mathfrak m$ does not imply $L_{\mathfrak m}^*1=0$.
By \eqref{eq:modified-adjoint}, the latter identity is equivalent to
\eqref{eq:Bk-cancellation-sufficient}.
This completes the proof of \cref{thm:indicial-main}.

\subsection{An algebraic Weyl model with a nonintegral root}\label{subsec:explicit-indicial-model}

We give an algebraic example with a nonintegral principal indicial root.
The corresponding compact metric is constructed in
Section~\ref{sec:geometric-realization}.

\begin{proposition}[A nonintegral principal root for $n=14$, $k=3$]\label{prop:explicit-indicial-model}
Let $J$ be an orthogonal complex structure on $\mathbb R^{14}$,
so that $J^T=-J$ and $J^2=-I$. Define
\begin{equation}\label{eq:model-Weyl-tensor}
\mathcal W_{iajb}
={}J_{ij}J_{ab}-J_{ib}J_{aj}+2J_{ia}J_{jb}-\frac{3}{13}(\delta_{ij}\delta_{ab}-\delta_{ib}\delta_{aj}).
\end{equation}
Then $\mathcal W$ is an algebraic Weyl tensor. Set
$C_0=\frac{2}{3}\mathcal W_{iajb}\theta^a\theta^b$.
The geometric Weyl tensor in \eqref{eq:C0-Weyl} has the opposite sign.
We obtain
\begin{equation}\label{eq:model-C0}
C_0(\theta)=2(J\theta)\otimes(J\theta)
-\frac{2}{13}(I-\theta\otimes\theta).
\end{equation}
The unique admissible solution of the spherical cell equation is
\begin{equation}\label{eq:model-cell-constant}
\varphi_2=c=\frac{3\sqrt{5}-1}{26}.
\end{equation}
The corresponding principal indicial root is
\begin{equation}\label{eq:model-indicial-root}
\mu_*=\frac{37-\sqrt{5}}{11},\qquad
\frac{8}{3}<\mu_*<4=n-4k+2,\qquad \mu_*\notin\mathbb N.
\end{equation}
\end{proposition}
\begin{proof}
Since $J^T=-J$, the tensor in \eqref{eq:model-Weyl-tensor}
has the usual curvature symmetries. The first Bianchi identity is
\[
 \mathcal W_{iajb}+\mathcal W_{ijba}+\mathcal W_{ibaj}=0,
\]
This follows by expanding the three terms containing $J$.
Since $J^TJ=I$, contraction gives
\[
 \sum_i\mathcal W_{iaib}=3\delta_{ab}-\frac{3}{13}(14-1)\delta_{ab}=0.
\]
Hence the Ricci contraction vanishes. Contracting with
$\theta^a\theta^b$, we obtain
\[
\mathcal W_{iajb}\theta^a\theta^b
=3(J\theta)_i(J\theta)_j-\frac{3}{13}(\delta_{ij}-\theta_i\theta_j),
\]
which proves \eqref{eq:model-C0}.

For $\varphi_2\equiv c$, the eigenvalues of
$S_4=K_2[c]+C_0$ corresponding to the radial direction,
the $J\theta$ direction, and the remaining twelve
tangential directions are, respectively,
\[
 x=-6c,\qquad
 y=2c+\frac{24}{13},\qquad
 z=2c-\frac{2}{13}.
\]
Expanding $(1+xu)(1+yu)(1+zu)^{12}$ gives,
for $j=1,2,3$,
\[
 \sigma_j=\binom{12}{j}z^j+(x+y)\binom{12}{j-1}z^{j-1}
 +xy\binom{12}{j-2}z^{j-2},
\]
where a binomial coefficient with a negative lower index is taken
to be zero. Substituting $x,y,z$, we obtain
\begin{equation}\label{eq:model-symmetric-polynomials}
\begin{aligned}
\sigma_1(S_4)&=20c,\\
\sigma_2(S_4)&=\frac{12}{13}(169c^2-2),\\
\sigma_3(S_4)&=\frac{32}{169}(13c-1)(169c^2+13c-11).
\end{aligned}
\end{equation}
For $c$ given by \eqref{eq:model-cell-constant}, we have
$\sigma_1(S_4)>0$, $\sigma_2(S_4)>0$, and $\sigma_3(S_4)=0$.
The Newton eigenvalues are the second elementary symmetric functions
of the remaining eigenvalues of $S_4$. Before substituting $c$,
these are $12yz+66z^2$, $12xz+66z^2$, and
$xy+11(x+y)z+55z^2$. At the stated value of $c$, the three
distinct eigenvalues of $T^2(S_4)$ are
\[
\begin{aligned}
a=\frac{252-36\sqrt{5}}{13},\quad b=\frac{1836-756\sqrt{5}}{169},\quad b_\perp=\frac{1056-132\sqrt{5}}{169}.
\end{aligned}
\]
Here $a$ is the radial eigenvalue, $b$ corresponds to $J\theta$,
and $b_\perp$ has multiplicity $12$. All three are positive.
Thus $S_4\in\partial\Gamma_3$ and $T^2(S_4)>0$.
Uniqueness of the spherical cell gives \eqref{eq:model-cell-constant}.

The matrix $S_4$ is diagonal in this splitting, and so is
$T^2(S_4)$. Hence $V=0$. The radial eigenvalue $a$ and the
tangential trace
\[
\operatorname{tr}_{g_S}N_T=b+12b_\perp=\frac{1116-180\sqrt{5}}{13}
\]
are constant. By \eqref{eq:Lmu-high},
\[
L_\mu1=\mu\bigl(\operatorname{tr}_{g_S}N_T-(\mu+1)a\bigr).
\]
Since the constant function $1$ is positive, the corresponding
eigenvalue is the principal eigenvalue. Therefore
\[
\lambda(\mu)=a\mu(\mu_*-\mu),
\qquad
\mu_*=\frac{b+12b_\perp}{a}-1=\frac{37-\sqrt{5}}{11},
\]
Since $3<\mu_*<4$, the principal root is not an integer.
This proves the proposition.
\end{proof}

\section{Local asymptotic expansions and critical estimates}\label{sec:local-parametrix}
Throughout this section, let $m=\mu_*>2$ and let $g_\infty$ be the Kelvin
metric defined in Section~\ref{sec:green-end}. We write $r=|y|$ and use
$R$ as a rescaling parameter.

\subsection{Recursive construction and subcritical estimates}
For an integer $N$ with $2\le N<m$, define
\begin{equation}\label{eq:PN-parametrix}
 P_N=1-\sum_{j=2}^{N}r^{-j}\varphi_j.
\end{equation}
By Theorem~\ref{thm:first-cell} and the expansion of the Kelvin metric,
\[
 \cM[P_2]=S_4+O_\ell(r^{-1}),\qquad \sigma_k(S_4)=0.
\]
For $3\le j<m$, suppose that $P_{j-1}$ has been constructed.
Let $G_j$ be the coefficient of $r^{2-j}$ in
$\sigma_k(\cM[P_{j-1}])$. By \eqref{eq:exact-rescaled-w}, for
$\phi\in C^\infty(\mathbb S^{n-1})$ we have
\begin{align*}
 &\cM[P_{j-1}-r^{-j}\phi]-\cM[P_{j-1}]
 =r^{2-j}K_j[\phi]+O_\ell(r^{1-j}),\\
 &\sigma_k(\cM[P_{j-1}-r^{-j}\phi])
 -\sigma_k(\cM[P_{j-1}])
 =r^{2-j}L_j\phi+O_\ell(r^{1-j}).
\end{align*}
The quadratic term is $O_\ell(r^{4-2j})$ and is therefore
$O_\ell(r^{1-j})$ for $j\ge3$.
Since $L_j$ is invertible by Theorem~\ref{thm:indicial-main},
we define $\varphi_j$ by
\begin{equation}\label{eq:triangular-recursion}
 L_j\varphi_j=-G_j.
\end{equation}
The recursion cancels all terms through order $r^{2-N}$.
For each fixed nonnegative integer $\ell$,
\begin{equation}\label{eq:subcritical-residual}
 \sigma_k(\cM[P_N])=O_\ell(r^{1-N}),\qquad
 \cM[P_N]=S_4+O_\ell(r^{-1}),
\end{equation}
Here $S_4$ is viewed as a homogeneous matrix field of degree zero. For $0<\mu<m$, let $\zeta_\mu$ be the unique smooth solution of
\[
 L_\mu\zeta_\mu=1.
\]
Writing $\zeta_\mu=\psi_\mu z$, we obtain
\[
 -N_T:\nabla_S^2 z+
 \bigl(2(\mu+1)V-2N_T\nabla_S\log\psi_\mu\bigr)\cdot\nabla_S z
 +\lambda(\mu)z=\frac{1}{\psi_\mu}.
\]
Since $\lambda(\mu)>0$, the maximum principle applied to $-z$
shows that $z>0$. Hence $\zeta_\mu>0$.

\begin{lemma}[Quantitative improvement of a parametrix remainder]\label{lem:quantified-remainder-improvement}
Let $P_N$ be given by \eqref{eq:PN-parametrix} and
\eqref{eq:triangular-recursion}, where $2\le N<m$.
Suppose that
\[
|W-P_N|\le C_\gamma r^{-\gamma},
\qquad 2<\gamma<\min\{N+1,\mu_*\}.
\]
Then, for every $\gamma<\mu<\min\{N+1,\mu_*\}$,
\begin{equation}\label{eq:quantified-remainder-conclusion}
|W-P_N|\le C_\mu r^{-\mu}.
\end{equation}
\end{lemma}
\begin{proof}
The recursion and the geometric expansion give
\[
\sigma_k(\cM[P_N])=O(r^{1-N}),\qquad
\cM[P_N]=S_4+O(r^{-1}).
\]
Set
\[
W_\pm=P_N\pm Kr^{-\mu}\zeta_\mu,
\qquad b(r)=Kr^{2-\mu}.
\]
The Schouten formula \eqref{eq:schouten-w} gives
\begin{align*}
 \cM[W_\pm]-\cM[P_N]=\mp b(r)K_\mu[\zeta_\mu]+E_\pm,\quad |E_\pm|\le C\bigl(r^{-1}b(r)+r^{-2}b(r)^2\bigr).
\end{align*}
To estimate the error, set $H_\pm=W_\pm-P_N$.
Then
\[
 |D^iH_\pm|\le Cb(r)r^{-2-i},
 \qquad i=0,1,2.
\]
The metric correction and the terms involving
$P_N-1=O_2(r^{-2})$ give lower-order errors.
The nonlinear remainder consists of terms containing
at least two factors of $H_\pm$ or its derivatives.
For sufficiently small $b(r)$, Taylor's formula for
$\sigma_k$, together with
\[
 T^{k-1}(\cM[P_N])=T^{k-1}(S_4)+O(r^{-1}),
 \qquad L_\mu\zeta_\mu=1,
\]
yields
\begin{equation}\label{eq:remainder-barrier-taylor}
 \sigma_k(\cM[W_\pm])=\mp b(r)+\mathcal E_\pm,\quad |\mathcal E_\pm|\le C\bigl(r^{1-N}+r^{-1}b(r)+b(r)^2\bigr).
\end{equation}
The constant is independent of $K$ and $r_0$ whenever
$\sup_{r\ge r_0}b(r)$ is sufficiently small.

Choose $K_0>\frac{C_\gamma}{\min_{\mathbb S^{n-1}}\zeta_\mu}+1$
and set
\(
K=K_0 r_0^{\mu-\gamma}.
\)
Then $W_-\le W\le W_+$ at $r=r_0$.
Although $K$ depends on $r_0$, we have
\[
\sup_{r\ge r_0}b(r)\le K_0 r_0^{2-\gamma}\longrightarrow0.
\]
Moreover, since $\mu<N+1$, \eqref{eq:remainder-barrier-taylor} implies
\begin{equation}\label{eq:remainder-barrier-uniform-ratio}
\sup_{r\ge r_0}\frac{|\mathcal E_\pm|}{b(r)}
\le C\bigl(K_0^{-1}r_0^{\gamma-N-1}
             +r_0^{-1}+K_0 r_0^{2-\gamma}\bigr)
\longrightarrow0.
\end{equation}
Fix $K_0$ and then choose $r_0$ sufficiently large.
Both barriers are positive, and their normalized matrices remain near
$S_4$. The lower symmetric functions are positive in this neighborhood.
By \eqref{eq:remainder-barrier-uniform-ratio},
$\sigma_k(\cM[W_-])>0$ and $\sigma_k(\cM[W_+])<0$.
Thus $W_-$ is a strict lower barrier and $W_+$ is a strict upper barrier.

Both barriers converge uniformly to $1$. By Lemma~\ref{lem:exterior-comparison-normalization},
\[
 W_-\le W\le W_+,\qquad |W-P_N|\le K\|\zeta_\mu\|_\infty r^{-\mu}.
\]
\end{proof}

\begin{proof}[Proof of the subcritical expansion in \cref{thm:high-dim-main}]
By Theorem~\ref{thm:normalized-green-entrance-derived} with $j=2$
and Theorem~\ref{thm:first-cell},
\[
 |W-P_2|=O(r^{-\gamma}),\qquad 2<\gamma<\min\{3,\alpha\}.
\]
The preceding lemma then gives the estimate for every
$2<\mu<\min\{3,m\}$. If $N+1<m$, then
\[
 |W-P_{N+1}|\le |W-P_N|+r^{-N-1}\|\varphi_{N+1}\|_\infty.
\]
The estimate for $P_N$ therefore supplies the initial bound
needed to apply the lemma to $P_{N+1}$. Induction up to
$J_*=\lceil m\rceil-1$ proves \eqref{eq:local-param-intro}.
\end{proof}

\subsection{Nonintegral first root}

Suppose $m\notin\mathbb N$ and set $J=\lfloor m\rfloor$. For a fixed $B\in\mathbb R$, put
\[
 P_{J,B}=P_J+B r^{-m}\psi_*.
\]
Since $L_m\psi_*=0$, the leading linear term vanishes.
The matrix expansion and Taylor's formula give, for each fixed $\ell$,
\[
 \sigma_k(\cM[P_{J,B}])
 =O_\ell(r^{1-J})+O_\ell(r^{1-m})+O_\ell(r^{4-2m})
 =o(r^{2-m}).
\]
Here we use $J+1>m>2$. Thus the local recursion does not
determine $B$. The coefficient for the Green function is identified
in Section~\ref{sec:adjoint-flux}.

\subsection{Integral first root}

Suppose that $m\in\mathbb N$. Then
\begin{equation}\label{eq:critical-forcing}
\sigma_k(\cM[P_{m-1}])
=r^{2-m}G_m(\theta)+O_\ell(r^{1-m}).
\end{equation}
By Theorem~\ref{thm:indicial-main}, the equation
$L_m\varphi_m=-G_m$ is solvable if and only if
\[
\langle\psi_*^\dagger,G_m\rangle=0.
\]
For the resonant case, define the leading homogeneous operator
\[
 \mathcal L_0 h:=r^4 T^{k-1}(S_4):D^2h
 =r^{d+4}\mathcal L_\infty h,
\]
where $d=4(k-1)$ as in Section~\ref{sec:indicial-parametrix}. By homogeneity,
\[
 \mathcal L_0[-r^{-\mu}\phi]=r^{2-\mu}L_\mu\phi.
\]
Differentiation in $\mu$ at $m$, with $\phi=\psi_*$ fixed, gives
\[
 \mathcal L_0[r^{-m}\log r\,\psi_*]
 =r^{2-m}(L_m'\psi_*-(\log r)L_m\psi_*)
 =r^{2-m}L_m'\psi_*.
\]
The Fredholm alternative gives
\begin{equation}\label{eq:alog-proof}
a_{\log}
=-\frac{\langle\psi_*^\dagger,G_m\rangle}{\tau_*}
\end{equation}
and there is a unique smooth function $\varphi_m$ satisfying
\[
G_m+a_{\log}L_m'\psi_*+L_m\varphi_m=0,
\qquad
\langle\psi_*^\dagger,\varphi_m\rangle=0.
\]
In particular, $a_{\log}=0$ if and only if
$\langle\psi_*^\dagger,G_m\rangle=0$.
The resonant approximation
\begin{equation}\label{eq:Pres-general}
P_m
=P_{m-1}+a_{\log}r^{-m}\log r\,\psi_*-r^{-m}\varphi_m
\end{equation}
has residual
\begin{equation}\label{eq:Pres-residual}
\sigma_k(\cM[P_m])
=O_\ell(r^{1-m}(1+\log r)^2).
\end{equation}
To verify the remainder, set
$H=r^{-m}(a_{\log}\log r\,\psi_*-\varphi_m)$.
The normalized matrix increment satisfies
\[
 \cM[P_{m-1}+H]-\cM[P_{m-1}]
 =r^4D^2H+O_\ell(r^{1-m}(1+\log r)).
\]
Expanding $\sigma_k$ about $\cM[P_{m-1}]$ gives
\begin{align*}
 \sigma_k(\cM[P_m])=r^{2-m}(G_m+a_{\log}L_m'\psi_*+L_m\varphi_m)+O_\ell(r^{1-m}(1+\log r))
       +O_\ell(r^{4-2m}(1+\log r)^2).
\end{align*}
The coefficient of $r^{2-m}$ vanishes by the Fredholm equation.
Since $m\ge3$, we have $4-2m\le1-m$.
This proves \eqref{eq:Pres-residual} for each fixed $\ell$.

\subsection{The critical remainder estimate}\label{subsec:critical-indicial-trapping}

Define the local approximation at the critical order by
\begin{equation}\label{eq:critical-base-parametrix}
W_0=
\begin{cases}
P_J,\qquad J=\lfloor m\rfloor, & m\notin\N,\\[1mm]
P_m, & m\in\N.
\end{cases}
\end{equation}
The approximation $W_0$ contains the locally determined terms
through the critical order but not the free kernel term.
Set
\begin{equation}\label{eq:delta-local}
\delta_{\rm loc}=
\begin{cases}
\lfloor m\rfloor+1-m,&m\notin\N,\\[1mm]
1,&m\in\N.
\end{cases}
\end{equation}
In both cases $\delta_{\rm loc}>0$.
The recursion in the nonintegral case and \eqref{eq:Pres-residual}
in the integral case give
\begin{equation}\label{eq:critical-base-residual}
r^{m-2}|\sigma_k(\cM[W_0])|
\le Cr^{-\delta_{\rm loc}}(1+\log r)^{2k}.
\end{equation}
Also, for
\[
\eta_0:=\min\{1,m-2\}>0,
\]
the finite-jet expansion gives
\begin{equation}\label{eq:critical-base-coeff}
\cM[W_0]-S_4=O_\ell(r^{-\eta_0}(1+\log r)^M)
\end{equation}
for every fixed $\ell$ and some finite integer $M$.

\begin{proposition}[Critical-order estimate]\label{prop:critical-indicial-trapping}
Let $W$ be the normalized Green function and let $W_0$ be
defined by \eqref{eq:critical-base-parametrix}.
Then there exist $C>0$ and $r_0>0$ such that
\begin{equation}\label{eq:critical-W-trapping}
 |W-W_0|\le Cr^{-m}\qquad(r\ge r_0).
\end{equation}
In particular, $|\log W-\log W_0|\le Cr^{-m}$ for large $r$.
\end{proposition}
\begin{proof}
The subcritical estimates give
\begin{equation}\label{eq:subcritical-before-critical}
 |W-W_0|\le C_\mu r^{-\mu}\qquad(2<\mu<m).
\end{equation}
When $m$ is an integer, the additional terms in $W_0$ are
$O(r^{-m}(1+\log r))=o(r^{-\mu})$.
Thus \eqref{eq:subcritical-before-critical} holds in both cases.
We now use barriers with two indicial modes.

Write $\eta_0=\min(1,m-2)$, $\delta_{\rm loc}>0$ as in
\eqref{eq:delta-local}. Choose
\[
 \max\left\{2,m-\eta_0,\frac{m+2}{2}\right\}<\mu_0<m,
 \qquad 0<\delta<\min\{\delta_{\rm loc},\eta_0,m-2\}.
\]
Let $\psi_+=\psi_{m+\delta}>0$ be a fixed principal eigenfunction,
so $L_{m+\delta}\psi_+=\lambda(m+\delta)\psi_+$ with
$\lambda(m+\delta)<0$. Choose $K>0$ so that
$K\min\psi_*>2C_{\mu_0}$, and put $B=K r_0^{m-\mu_0}$.
Define for $r\ge r_0$
\begin{equation}\label{eq:two-mode-barriers}
 W_\pm=W_0\pm r^{-m}\bigl[B\psi_*-\left(\frac{r_0}{r}\right)^\delta\psi_+\bigr].
\end{equation}
For large $r_0$, the term $B\psi_*$ dominates the remainder in
\eqref{eq:subcritical-before-critical} and the term $\psi_+$ at
$r=r_0$. Hence $W_-\le W\le W_+$ on the inner boundary.
Both barriers are positive and tend uniformly to $1$ as $r\to\infty$.

Let $b=m-\mu_0>0$ and $a(r)=\left(\frac{r_0}{r}\right)^\delta$. Writing $H_\pm=W_\pm-W_0$, we have
\[
 |D^i H_\pm|\le Cr^{-m-i}(B+a(r)),\qquad i=0,1,2.
\]
Since $\mu_0>2$, we have
$r^{2-m}(B+a(r))\le Cr_0^{2-\mu_0}\to0$ uniformly for
$r\ge r_0$. The normalized matrix increment satisfies
\begin{align*}
 &\cM[W_\pm]-\cM[W_0]
=\pm r^{2-m}\bigl(-B K_m[\psi_*]+a(r)K_{m+\delta}[\psi_+]\bigr)+E_\pm,\\
 &|E_\pm|\le C\bigl(r^{1-m}(B+a(r))+r^{2-2m}(B+a(r))^2\bigr).
\end{align*}
The first error comes from the background metric and the lower-order
terms in $W_0$. The second comes from quadratic products in the
Schouten formula. After multiplication by $r^{m-2}$, the leading
Newton contraction for the upper barrier is
\[
 -B L_m\psi_*+a(r)L_{m+\delta}\psi_+
 =a(r)\lambda(m+\delta)\psi_+\le-c a(r).
\]
The corresponding term for the lower barrier has the opposite sign.
By \eqref{eq:exact-rescaled-w}, Taylor's formula, and
\eqref{eq:critical-base-residual}--\eqref{eq:critical-base-coeff},
we obtain, for both signs,
\begin{align*}
 \big|r^{m-2}\sigma_k(\cM[W_\pm])
        \mp a(r)L_{m+\delta}\psi_+\big|
 \le &C\big[r^{-\delta_{\rm loc}}(1+\log r)^{2k}+r^{-\eta_0}(1+\log r)^M(B+a)\\
 &+r^{-(m-2)}(B+a)^2\big].
\end{align*}
Here we expand $\sigma_k$ at $\cM[W_0]$ and use
\[
 T^{k-1}(\cM[W_0])-T^{k-1}(S_4)=O(r^{-\eta_0}(1+\log r)^M).
\]
Divide the right-hand side by $a(r)$ and set
$s=\log\frac{r}{r_0}\ge0$. Since $B+a(r)\le Cr_0^b$, the three
terms are bounded by
\begin{align*}
 &C r_0^{-\delta_{\rm loc}}e^{-(\delta_{\rm loc}-\delta)s}
                     (1+\log r_0+s)^{2k},\\
 &C r_0^{-(\eta_0-b)}e^{-(\eta_0-\delta)s}
                     (1+\log r_0+s)^M,\\
 &C r_0^{-(m-2-2b)}e^{-(m-2-\delta)s}.
\end{align*}
The choices of $\mu_0$ and $\delta$ imply
\[
 \eta_0-b>0,\qquad m-2-2b>0,\qquad
 \delta<\min\{\delta_{\rm loc},\eta_0,m-2\}.
\]
For $c>0$ and $q\ge0$,
\[
 \sup_{s\ge0}e^{-cs}(1+\log r_0+s)^q
 \le C_{c,q}(1+\log r_0)^q.
\]
It follows that all three error ratios tend uniformly to zero as
$r_0\to\infty$. Hence the two barriers have opposite strict
$\sigma_k$ signs. Their normalized matrices remain close to $S_4$,
so $\sigma_j>0$ for $j<k$. Thus $W_-$ lies in $\Gamma_k$ and
$W_+$ lies outside $\overline\Gamma_k$.
By Lemma~\ref{lem:exterior-comparison-normalization},
$W_-\le W\le W_+$ on the end. Since $r_0$ is now fixed and
$a(r)\le1$, we obtain \eqref{eq:critical-W-trapping}.
For large $r$, $W,W_0\in[\frac{1}{2},2]$. Hence
\[
 |\log W-\log W_0|\le 2|W-W_0|\le Cr^{-m}.
\]
\end{proof}

\section{Regularity of the Green end}\label{sec:regularity}

\begin{proposition}[Annular regularity]
\label{prop:first-cell-savin-regularity}
Let $A'\Subset A\Subset\mathbb R^n\setminus\{0\}$
be open annuli.
Set $q=\log W$ and define
\[
 Q_R(y)=R^2q(Ry),
 \qquad
 Q_0(y)=-|y|^{-2}
 \varphi_2\left(\frac{y}{|y|}\right).
\]
There exist $\beta\in(0,1)$, $C>0$, and $R_0>0$
such that
\begin{equation}\label{eq:first-cell-C2beta}
 \|Q_R\|_{C^{2,\beta}(\overline{A'})}\le C
 \qquad(R\ge R_0),\quad Q_R\longrightarrow Q_0
 \quad\text{in }C^2(\overline{A'})
 \quad\text{as }R\to\infty.
\end{equation}
In particular, $W$ is smooth for all sufficiently large
$r$, and
\[
 |Dq|=O(r^{-3}),
 \qquad
 |D^2q|=O(r^{-4})
 \qquad\text{as }r\to\infty.
\]
\end{proposition}

\begin{proof}
\emph{\bf Step 1. The rescaled equation.}
By \eqref{eq:first-cell-realization}, for some $\gamma>2$,
\[
 q(y)=-r^{-2}\varphi_2(\theta)+O(r^{-\gamma})+O(r^{-4}).
\]
Consequently,
\[
 \|Q_R-Q_0\|_{C^0(\overline A)}\longrightarrow0.
\]
Put $t=R^{-1}$. By \eqref{eq:normalized-first-cell-operator}
and the positive homogeneity of $\mathfrak f_k$,
\[
 \mathfrak f_k(\mathscr B_t[Q_R])=0
 \quad\text{in the viscosity sense},\qquad
 \mathscr B_0[Q_0](y)=|y|^{-4}S_4(\theta).
\]
By \eqref{eq:newton-positive-proof} and the homogeneity of the
Newton tensor,
\[
 T^{k-1}(\mathscr B_0[Q_0](y))
 =|y|^{-4(k-1)}T^{k-1}(S_4(\theta))\ge c_A I>0
 \qquad(y\in\overline A).
\]
Lemma~\ref{lem:uniform-cell-branch-constants} therefore shows that
$\mathfrak f_k$ is smooth and uniformly elliptic on a fixed
neighborhood of this compact set of matrices.

\medskip\noindent\emph{\bf Step 2. A Dirichlet reference solution.}
Fix a Euclidean ball $B=B_\rho(y_0)\Subset A$ and
$0<\beta_0<1$. Let
\[
 X=\{\zeta\in C^{4,\beta_0}(\overline B):
           \zeta|_{\partial B}=0\},\qquad
 Y=C^{2,\beta_0}(\overline B).
\]
For $t$ near zero and $\zeta$ near zero in $X$, define
\[
 \Phi(t,\zeta)=\mathfrak f_k(\mathscr B_t[Q_0+\zeta]).
\]
By Lemma~\ref{lem:geometric-jets} and smooth composition in
H\"older spaces, $\Phi$ is a smooth map into $Y$ on a neighborhood
of $(0,0)$. Moreover,
\[
 \Phi(0,0)=0,\qquad
 D_\zeta\Phi(0,0)[\zeta]=a^{ij}(y)D_{ij}\zeta,
\]
where
\[
 (a^{ij})=D\mathfrak f_k(\mathscr B_0[Q_0])
 =\frac{T^{k-1}(S_4)}{\operatorname{tr}T^{k-1}(S_4)},
 \qquad \lambda I\le(a^{ij})\le\Lambda I.
\]
The linear Dirichlet map from $X$ to $Y$ is an isomorphism by the
maximum principle and global Schauder theory on a ball
\cite[Chapter 6]{GilbargTrudinger}. The implicit function theorem
gives a family
\[
 \begin{aligned}
 &\widetilde Q_t=Q_0+\zeta(t),\qquad
   \zeta(t)|_{\partial B}=0,\\
 &\mathfrak f_k(\mathscr B_t[\widetilde Q_t])=0,\qquad
   \|\zeta(t)\|_{C^{4,\beta_0}(\overline B)}\le C_B|t|.
 \end{aligned}
\]
This construction does not use derivatives of $Q_R$.

\medskip\noindent\emph{\bf Step 3. The equation for the difference.}
In Euclidean coordinates, write $J_t=g_t^{-\frac{1}{2}}$ and
$\Gamma_t^a=(\Gamma^a_{ij}(g_t))_{ij}$. For $p\in\mathbb R^n$, set
\[
 G_t(p,y)=J_tpp^TJ_t-\frac12p^Tg_t^{-1}p\,I.
\]
The rescaled matrix is
\[
 \mathscr B_t[Q]
 =t^{-2}(A_{g_t})^\sharp
  +J_t(D^2Q-\Gamma_t^aD_aQ)J_t+t^2G_t(DQ,y).
\]
Set $u_t=Q_R-\widetilde Q_t$ and
$S_t=\mathscr B_t[\widetilde Q_t]$. Define
\[
 \begin{aligned}
 F_t(M,p,z,y)=\mathfrak f_k\Bigl(S_t
   +J_t(M-\Gamma_t^ap_a)J_t+t^2\bigl[G_t(D\widetilde Q_t+p,y)
                 -G_t(D\widetilde Q_t,y)\bigr]\Bigr).
 \end{aligned}
\]
The function $F_t$ is defined for all $(M,p,z,y)$, although it is
independent of $z$. If $\chi$ touches $u_t$ from above or below,
then $\widetilde Q_t+\chi$ touches $Q_R$ from the same side.
Hence
\[
 F_t(D^2u_t,Du_t,u_t,y)=0
 \quad\text{in the viscosity sense}.
\]
Here the equation uses the globally defined function $\mathfrak f_k$.

\medskip\noindent\emph{\bf Step 4. Uniform small-perturbation estimates.}
By Step 2, $S_t\to\mathscr B_0[Q_0]$ uniformly on $\overline B$.
Choose $\delta>0$ such that the matrix argument of $F_t$ remains
in the fixed smooth Newton-positive neighborhood whenever
\[
 \|M\|_{\mathrm{op}},\ |p|,\ |z|\le3\delta,
 \qquad y\in\overline B,
\]
for all sufficiently small $t$. The following estimates have
constants independent of $t$. Then we have
\[
 \begin{aligned}
 &F_t(M+P,p,z,y)\ge F_t(M,p,z,y)\qquad(P\ge0),\\
 &\lambda_B\|P\|_{\mathrm{op}}
 \le F_t(M+P,p,z,y)-F_t(M,p,z,y)
 \le\Lambda_B\|P\|_{\mathrm{op}},\\
 &F_t(0,0,z,y)=0,\\
 &\|F_t\|_{C^2(\{\|M\|_{\mathrm{op}},|p|,|z|\le\delta\}
                   \times\overline B)}\le K_B.
 \end{aligned}
\]
The first inequality holds for all jets by monotonicity of
$\mathfrak f_k$. The second holds for $P\ge0$ with
$\|M\|_{\mathrm{op}},\|P\|_{\mathrm{op}},|p|,|z|\le\delta$.
Indeed, the corresponding matrix segment stays in the selected
neighborhood, and
\[
 c\operatorname{tr}P
 \le\int_0^1D\mathfrak f_k(\mathcal X_\tau):J_tPJ_t\,d\tau
 \le C\operatorname{tr}P,
\]
where $\mathcal X_\tau$ denotes the matrix argument at $M+\tau P$.
The last estimate follows from the reference solution and the
smooth metric coefficients.

On $B_1$, put
\[
 w_t(x)=u_t(y_0+\rho x),\qquad
 \mathcal F_t(M,p,z,x)
 =F_t(\rho^{-2}M,\rho^{-1}p,z,y_0+\rho x).
\]
Then $\mathcal F_t(D^2w_t,Dw_t,w_t,x)=0$ in the viscosity sense.
The preceding estimates give the uniform structural bounds in
H1, H2 and H4 of \cite{Savin2007}, with a common jet radius
$\delta_1>0$ depending also on $\rho$.

For a center $x_c\in B_{\frac{1}{2}}$, define
\[
 w_{t,c}(x)=w_t\left(x_c+\frac{x}{2}\right),\qquad
 \mathcal F_{t,c}(M,p,z,x)
 =\mathcal F_t\left(4M,2p,z,x_c+\frac{x}{2}\right).
\]
These operators are defined on $B_1$ and have common structural
constants and a common jet radius $\delta_2>0$.
By \cite[Proposition 4.1]{Savin2007}, the improvement factor
$\vartheta\in(0,1)$, exponent $\beta\in(0,1)$ and starting radius
$r_1>0$ can be chosen uniformly in $t$ and $x_c$.

Choose $r_*\le\min\{r_1,\frac{1}{4}\}$ and suppose that
$\|w_t\|_{L^\infty(B_1)}\le r_*^{2+\beta}$.
Starting with $P_0=0$, apply the improvement result at the radii
$r_j=r_*\vartheta^j$. At each step,
\[
 \|w_{t,c}-P_j\|_{L^\infty(B_{r_j})}\le r_j^{2+\beta},
 \qquad
 \mathcal F_{t,c}(D^2P_j,DP_j(0),P_j(0),0)=0.
\]
The successive polynomials satisfy
\[
 \|P_{j+1}-P_j\|_{L^\infty(B_{r_{j+1}})}
 \le r_j^{2+\beta}+r_{j+1}^{2+\beta}.
\]
Equivalence of norms on quadratic polynomials gives
\begin{equation}\label{eq:savin-increments}
 |D^\ell(P_{j+1}-P_j)(0)|
 \le C_\vartheta r_j^{2+\beta-\ell},
 \qquad \ell=0,1,2.
\end{equation}
Choose $r_*$ sufficiently small that
\[
 \max_{0\le\ell\le2}
 \frac{C_\vartheta r_*^{2+\beta-\ell}}
      {1-\vartheta^{2+\beta-\ell}}<\frac{\delta_2}{2}.
\]
The estimates keep the jets in the required neighborhood at every
step. The polynomials converge in their coefficients to a quadratic
polynomial $P_{t,c}$, and
\[
 |w_{t,c}(x)-P_{t,c}(x)|\le C|x|^{2+\beta}
 \qquad(|x|\le r_*).
\]
Indeed, if $r_{j+1}<|x|\le r_j$, the approximation at radius $r_j$
and the coefficient tail in \eqref{eq:savin-increments} give an
error bounded by $Cr_j^{2+\beta}\le
C\vartheta^{-2-\beta}|x|^{2+\beta}$.
The uniform quadratic approximation at all centers and comparison
of polynomials on overlapping balls yield
\[
 \|w_t\|_{C^{2,\beta}(B_{\frac{1}{2}})}\le C.
\]
Thus the smallness threshold in \cite[Theorem 1.3]{Savin2007}
can be chosen independently of $t$.

\medskip\noindent\emph{\bf Step 5. Convergence and smoothness.}
Steps 1 and 2 give
\[
 \|w_t\|_{L^\infty(B_1)}
 \le\|Q_R-Q_0\|_{C^0(\overline B)}+C_Bt\longrightarrow0.
\]
Step 4 therefore applies for all sufficiently large $R$.
A finite covering of $\overline{A'}$ gives
\[
 \sup_{R\ge R_0}\|Q_R\|_{C^{2,\beta}(\overline{A'})}<\infty.
\]
The compact embedding into $C^2$ and the $C^0$ convergence in
Step 1 imply \eqref{eq:first-cell-C2beta}. In particular,
$\mathscr B_t[Q_R]$ converges uniformly to $\mathscr B_0[Q_0]$
on $\overline{A'}$ and lies in the smooth uniformly elliptic
neighborhood for large $R$. Interior difference quotients and
linear Schauder estimates \cite[Section~6.4]{GilbargTrudinger}, followed by differentiation of the smooth
equation, give $Q_R\in C^\infty(A')$.
Taking an annulus containing the unit sphere proves smoothness
for all sufficiently large $r$. Finally,
\[
 D^\ell q(Ry)=R^{-2-\ell}D^\ell Q_R(y),
 \qquad \ell=1,2,
\]
which gives the stated decay estimates.
\end{proof}

\section{Adjoint flux and asymptotic coefficient}\label{sec:adjoint-flux}
Recall the notation
\[
 d=4(k-1),\qquad \mathfrak m=n-d-2,\qquad m=\mu_*>2,
\]
and
\[
 N_\infty(y)=r^{-d}N(\theta),\qquad
 \cL_\infty u=N_\infty:D^2u.
\]
Set $\nu_*=\mathfrak m-m$ and let $S_r=\{y\in\mathbb R^n:|y|=r\}$.
The formal adjoint of $\cL_\infty$ with respect to Euclidean measure is
\[
 \cL_\infty^*v=\partial_i\partial_j(N_\infty^{ij}v).
\]

\subsection{The adjoint solution and flux identity}
Put $s=\log r$. For a smooth function $z=z(s,\theta)$, formula~\eqref{eq:Lmu-high} gives
\begin{equation}\label{eq:cylinder-operator}
\begin{aligned}
 \cL_\infty(r^{-m}z)=r^{-m-d-2}\cP z,\quad \cP z=-L_mz+L_m'\partial_sz-\frac{1}{2}L_m''\partial_s^2z.
\end{aligned}
\end{equation}
To verify this identity, set $u=r^{-m}z$. In a radial--tangential orthonormal frame, the Euclidean Hessian satisfies
\begin{align*}
 r^{m+2}D^2u(e_r,e_r)&=z_{ss}-(2m+1)z_s+m(m+1)z,\\
 r^{m+2}D^2u(e_r,e_a)&=(\nabla_S z_s)_a-(m+1)(\nabla_S z)_a,\\
 r^{m+2}D^2u(e_a,e_b)&=(\nabla_S^2z)_{ab}+(z_s-mz)\delta_{ab}.
\end{align*}
Contracting these identities with $N$ proves \eqref{eq:cylinder-operator}. Set
\begin{equation}\label{eq:vstar}
 v_*(y)=r^{-\nu_*}\psi_*^\dagger(\theta).
\end{equation}
We show that $\cL_\infty^*v_*=0$. Let
$\Phi\in C_c^\infty(\mathbb R^n\setminus\{0\})$ and write
$\Phi=r^{-m}z(s,\theta)$. Since
$dy=r^n\,ds\,d\theta$ and $m+\nu_*+d+2=n$, integration by parts in $s$ gives
\[
 \int_{\mathbb R^n}v_*\cL_\infty\Phi\,dy
 =\int_{\mathbb R\times\mathbb S^{n-1}}\psi_*^\dagger\cP z\,ds\,d\theta
 =-\int_{\mathbb R}\langle L_m^*\psi_*^\dagger,z(s,\cdot)\rangle\,ds=0.
\]
Thus $\cL_\infty^*v_*=0$ in the distributional sense. Since $v_*$ and the coefficients are smooth away from the origin, the equality also holds pointwise.

For $h\in C^2$ on the punctured space or an exterior domain, define
\begin{equation}\label{eq:Wronskian-current}
 \cJ[h]^i=v_*N_\infty^{ij}\partial_jh
 -h\,\partial_j(v_*N_\infty^{ij}).
\end{equation}
The symmetry of $N_\infty$ and the equation $\cL_\infty^*v_*=0$ give
\begin{equation}\label{eq:Wronskian-div}
 \operatorname{div}_{\mathrm E}\cJ[h]=v_*N_\infty^{ij}\partial_{ij}h-h\,\partial_{ij}(v_*N_\infty^{ij})=v_*\cL_\infty h-h\cL_\infty^*v_*=v_*\cL_\infty h.
\end{equation}

In the radial--tangential orthonormal splitting, write
\[
 N=\begin{pmatrix}a&V^T\\ V&N_T\end{pmatrix},
 \qquad T=\operatorname{tr}_{g_S}N_T.
\]
The polar divergence formula, applied to $v_*N_\infty$, gives
\begin{align*}
 &e_r\cdot\operatorname{div}_{\mathrm E}(v_*N_\infty)
 =r^{-\nu_*-d-1}\bigl[(m+1)a\psi_*^\dagger
    +\operatorname{div}_S(\psi_*^\dagger V)-T\psi_*^\dagger\bigr],\\
 &D(Br^{-m}\psi_*)=Br^{-m-1}(-m\psi_*e_r+\nabla_S\psi_*).
\end{align*}
Let $h_B=Br^{-m}\psi_*$. Using $m+\nu_*+d+2=n$ and integrating by parts on the sphere, we obtain
\begin{align*}
 \int_{S_r}\cJ[h_B]\cdot e_r\,dS=B\int_{\mathbb S^{n-1}}\psi_*^\dagger
 \bigl[2V\cdot\nabla_S\psi_*+\{T-(2m+1)a\}\psi_*\bigr]\,d\theta=B\langle\psi_*^\dagger,L_m'\psi_*\rangle.
\end{align*}
Consequently, by \eqref{eq:tau-derivative},
\begin{equation}\label{eq:Wronskian-detection}
 \int_{S_r}\cJ[h_B]\cdot e_r\,dS=B\tau_*,\qquad \tau_*<0.
\end{equation}

\subsection{A Liouville theorem on the cylinder}
Since
\[
 L_m'=2V\cdot\nabla_S+T-(2m+1)a,
 \qquad L_m''=-2a,
\]
the principal matrix of $\cP$ on $\mathbb R\times\mathbb S^{n-1}$ is
\begin{equation}\label{eq:cylinder-principal-N}
 \mathbf N(\theta)=\begin{pmatrix}a&V^T\\V&N_T\end{pmatrix}
 =N(\theta)\ge c_0 I.
\end{equation}

\begin{theorem}[Liouville theorem on the cylinder]\label{thm:highdim-cylinder-Liouville}
Suppose that $z\in L^\infty(\mathbb R\times\mathbb S^{n-1})$ satisfies $\cP z=0$ in the distributional sense. Then $z=B\psi_*$ for a unique constant $B\in\mathbb R$, that is,
\begin{equation}\label{eq:cylinder-Liouville-conclusion}
 z(s,\theta)=B\psi_*(\theta).
\end{equation}
\end{theorem}

\begin{proof}
Elliptic regularity \cite[Section~7.4]{Grubb2009} gives $z\in C^\infty(\mathbb R\times\mathbb S^{n-1})$. Set
\[
 w=\frac{z}{\psi_*},\qquad
 \widetilde\cP w=\frac{1}{\psi_*}\cP(\psi_*w),\qquad
 \rho=\psi_*\psi_*^\dagger.
\]
Since $\psi_*>0$ on the compact sphere, $w$ is bounded.
The equation $L_m\psi_*=0$ implies that $\widetilde\cP$ has no zeroth-order term and that its principal matrix is $\mathbf N$. For $\Phi\in C_c^\infty(\mathbb R\times\mathbb S^{n-1})$,
\begin{equation}\label{eq:invariant-density-cylinder}
 \int_{\mathbb R\times\mathbb S^{n-1}}\rho\,\widetilde\cP\Phi\,ds\,d\theta
 =\int_{\mathbb R\times\mathbb S^{n-1}}\psi_*^\dagger\cP(\psi_*\Phi)\,ds\,d\theta=0.
\end{equation}
Here we used integration by parts in $s$ and $L_m^*\psi_*^\dagger=0$.

For $\xi\in\mathbb R$, define an operator on $\mathbb S^{n-1}$ by
\[
 \widetilde\cP_\xi\phi=e^{-i\xi s}\widetilde\cP(e^{i\xi s}\phi).
\]
The coefficients of $\widetilde\cP$ are independent of $s$.
In \eqref{eq:invariant-density-cylinder}, take
$\Phi=\chi(s)f(\theta)$ with $\int_{\mathbb R}\chi(s)\,ds=1$. Then
\[
 \int_{\mathbb S^{n-1}}\rho\,\widetilde\cP_0 f\,d\theta=0.
\]
For a smooth complex-valued function $F$, the product rule gives
\begin{equation}\label{eq:carre-cylinder}
 \widetilde\cP|F|^2-2\operatorname{Re}(\overline F\,\widetilde\cP F)
 =2\bigl(\nabla_{s,\theta}F\bigr)^*\mathbf N\nabla_{s,\theta}F.
\end{equation}
Here $\nabla_{s,\theta}$ is the gradient for the product metric, and ${}^*$ denotes conjugate transpose. Taking $F=e^{i\xi s}\phi(\theta)$ and integrating over the sphere gives
\begin{align*}
 -\operatorname{Re}\int_{\mathbb S^{n-1}}\rho\,\overline\phi\,\widetilde\cP_\xi\phi\,d\theta=\int_{\mathbb S^{n-1}}\rho
 \begin{pmatrix}i\xi\phi\\\nabla_S\phi\end{pmatrix}^{\!*}
 \mathbf N\begin{pmatrix}i\xi\phi\\\nabla_S\phi\end{pmatrix}\,d\theta\ge c_0\int_{\mathbb S^{n-1}}\rho(\xi^2|\phi|^2+|\nabla_S\phi|^2)\,d\theta.
\end{align*}
In particular,
\[
 \ker\widetilde\cP_\xi=\{0\}\quad(\xi\ne0),\qquad
 \ker\widetilde\cP_0=\operatorname{span}\{1\}.
\]
For each $\xi\in\mathbb R$, the elliptic operator
$\widetilde\cP_\xi:H^{\ell+2}(\mathbb S^{n-1})\to H^\ell(\mathbb S^{n-1})$
has index zero \cite[Section~8.3]{Grubb2009}. Indeed, its principal part is $N_T:\nabla_S^2$, and it is homotopic through elliptic operators to $\Delta_S-1$.
Thus $\widetilde\cP_\xi$ is invertible for $\xi\ne0$.

Take the Fourier transform in $s$, with the convention
$\widehat{\partial_s w}=i\xi\widehat w$.
Since $w$ is bounded, it defines a tempered distribution, and
\[
 \widetilde\cP_\xi\widehat w=0
 \quad\text{in }\mathcal D'(\mathbb R\times\mathbb S^{n-1}).
\]
For $\xi\ne0$, the inverse of $\widetilde\cP_\xi$ depends smoothly on $\xi$ in the relevant Sobolev operator norms. The same is true for the formal transpose with respect to the bilinear distribution pairing.
Let $f\in C_c^\infty((\mathbb R\setminus\{0\})\times\mathbb S^{n-1})$.
Solving the transposed equation at each frequency gives a smooth function $g$ with the same compact frequency support and
\[
 (\widetilde\cP_\xi)^{\mathrm t}g=f,\qquad
 \langle\widehat w,f\rangle
 =\langle\widetilde\cP_\xi\widehat w,g\rangle=0.
\]
Thus $\operatorname{supp}\widehat w\subset\{0\}\times\mathbb S^{n-1}$.
For $f_0\in C^\infty(\mathbb S^{n-1})$, define
\[
 w_{f_0}(s)=\int_{\mathbb S^{n-1}}w(s,\theta)f_0(\theta)\,d\theta
\]
Its Fourier transform is supported at $0$. By the structure theorem for distributions supported at one point \cite[Exercise~3.6]{Grubb2009}, $w_{f_0}$ is a polynomial in $s$. Since it is bounded, it is constant. As $f_0$ is arbitrary, $\partial_s w=0$. We then have $\widetilde\cP_0w=0$, and the kernel identity gives $w=B$. This proves \eqref{eq:cylinder-Liouville-conclusion}.
\end{proof}

\subsection{Critical-order derivative estimates and flux convergence}
\begin{proof}[Completion of the proof of \cref{thm:high-dim-main}]
\emph{\bf Step 1. Linearization on annuli.}
Set
\[
 q_0=\log W_0,\qquad h=q-q_0,\qquad
 z_R(y)=R^mh(Ry),\qquad \varepsilon_R=R^{2-m}.
\]
By \eqref{eq:critical-W-trapping}, $|h|\le Cr^{-m}$.
On each fixed annulus $A\Subset\mathbb R^n\setminus\{0\}$, we have
\[
 \|z_R\|_{L^\infty(A)}\le C_A,\qquad
 Q_R-Q_{0,R}=\varepsilon_Rz_R,\qquad Q_{0,R}(y)=R^2q_0(Ry).
\]
By \cref{prop:first-cell-savin-regularity} and the explicit parametrix,
\[
 \|Q_R\|_{C^{2,\beta}(\overline A)}+\|Q_{0,R}\|_{C^{2,\beta}(\overline A)}\le C_A,
 \qquad Q_R,Q_{0,R}\longrightarrow Q_0\quad\text{in }C^2(\overline A),
\]
where the regularity estimates are applied on a slightly larger annulus. Put
\[
 t=\frac{1}{R},\qquad B_R=\mathscr B_t[Q_{0,R}],\qquad
 \widehat B_R=\mathscr B_t[Q_R],\qquad S(y)=|y|^{-4}S_4(\theta).
\]
The two normalizations satisfy
\[
 \cM[W_0](Ry)=|y|^4 W_0(Ry)^2 B_R(y).
\]
By homogeneity of $\sigma_k$ and \eqref{eq:critical-base-residual}--\eqref{eq:critical-base-coeff}, for any fixed $0<\delta_1<\min\{\delta_{\rm loc},\eta_0,1\}$,
\begin{equation}\label{eq:classical-residual}
 \|B_R-S\|_{C^{0,\beta}(\overline A)}\le C R^{-\delta_1},\qquad
 \|\sigma_k(B_R)\|_{C^{0,\beta}(\overline A)}\le C R^{2-m-\delta_1}.
\end{equation}
The differentiated finite expansions give the H\"older bounds on fixed annuli. The strict choice of $\delta_1$ absorbs the logarithmic factors.

Since $B_R,\widehat B_R\to S$ uniformly and $T^{k-1}(S)\ge c_A I$, the averaged matrix
\[
 A_R=\int_0^1 T^{k-1}\bigl(B_R+\tau(\widehat B_R-B_R)\bigr)\,d\tau
\]
satisfies $\lambda_A I\le A_R\le\Lambda_A I$ and $\|A_R\|_{C^{0,\beta}(\overline A)}\le C_A$ for large $R$. The segment need not lie in $\overline\Gamma_k$. It is enough that the polynomial Newton tensor is positive definite in a fixed neighborhood of $S$.

Recall $J_t=g_t^{-\frac{1}{2}}$, $\Gamma_t^a=(\Gamma^a_{ij}(g_t))_{ij}$ and the quadratic map $G_t$ from the preceding section. Put $p_R=DQ_R+DQ_{0,R}$. By polarization of $G_t$,
\begin{align*}
 &\mathcal D_R(p)=-J_t\Gamma_t^a p_a J_t+\frac{t^2}{2}\bigl[J_t(pp_R^T+p_Rp^T)J_t
                       -(p^Tg_t^{-1}p_R)I\bigr],\\
 &\frac{\widehat B_R-B_R}{\varepsilon_R}
 =J_tD^2z_R J_t+\mathcal D_R(Dz_R).
\end{align*}
The smooth metric expansion and the annular bounds give
\[
 \|J_t-I\|_{C^{0,\beta}}+\|\mathcal D_R\|_{C^{0,\beta}}\le CR^{-2}.
\]
Since $\sigma_k(\widehat B_R)=0$, the Newton tensor identity gives the exact linear equation
\begin{equation*}
\begin{aligned}
 &a_R^{ij}D_{ij}z_R+b_R^iD_i z_R=f_R,\\
 &(a_R^{ij})=J_tA_RJ_t,\qquad b_R^i=A_R:\mathcal D_R(e_i),\qquad f_R=-\frac{\sigma_k(B_R)}{\varepsilon_R}.
\end{aligned}
\end{equation*}
The coefficients satisfy, uniformly on fixed annuli,
\[
 \lambda I\le(a_R^{ij})\le\Lambda I,\qquad
 \|a_R\|_{C^{0,\beta}}\le C,\quad
 \|b_R\|_{C^{0,\beta}}\le CR^{-2},\quad
 \|f_R\|_{C^{0,\beta}}\le CR^{-\delta_1}.
\]
For $A'\Subset A$, the interior Schauder estimates \cite[Chapter 6]{GilbargTrudinger} give
\[
 \|z_R\|_{C^{2,\beta}(\overline{A'})}
 \le C\bigl(\|z_R\|_{L^\infty(A)}+\|f_R\|_{C^{0,\beta}(\overline A)}\bigr)\le C.
\]
Applying this estimate on an annulus containing the unit sphere and scaling back gives
\begin{equation}\label{eq:sharp-critical-derivs}
 |D^jh(y)|\le C_j r^{-m-j},\qquad j=0,1,2.
\end{equation}

\emph{\bf Step 2. Integrability of the defect.}
The exact matrix difference and the preceding Schauder estimate imply
\[
 |\widehat B_R-B_R|\le CR^{2-m}.
\]
By the polynomial structure of $T^{k-1}$ and \eqref{eq:classical-residual}, then we have
\begin{align*}
 |A_R-T^{k-1}(S)|\le C(R^{-\delta_1}+R^{2-m}),\quad |a_R-T^{k-1}(S)|\le C(R^{-\delta_1}+R^{2-m}+R^{-2}).
\end{align*}
Using these bounds in the linear equation gives
\[
 |T^{k-1}(S):D^2z_R|\le CR^{-\eta},\qquad
 \eta=\min\{\delta_1,2,m-2\}>0.
\]
Since $T^{k-1}(S)=|y|^{-d}N(\theta)$ and $D^2z_R(y)=R^{m+2}D^2h(Ry)$, we obtain
\begin{equation}\label{eq:integrable-defect}
 |\cL_\infty h(y)|\le Cr^{-d-m-2-\eta}.
\end{equation}
Define $\mathfrak F(r)=\int_{S_r}\cJ[h]\cdot e_r\,dS$. By $m+\nu_*+d+2=n$ and \eqref{eq:Wronskian-div}, for sufficiently large $r$ and every $s>r$,
\begin{align*}
 |\mathfrak F(s)-\mathfrak F(r)|
 =\left|\int_{r<|y|<s}v_*\cL_\infty h\,dy\right|\le C\int_r^s \rho^{-1-\eta}\,d\rho\le \frac{C}{\eta}r^{-\eta}.
\end{align*}
It follows that the finite limit $\mathfrak F_\infty=\lim_{r\to\infty}\mathfrak F(r)$ exists and
\[
 |\mathfrak F(r)-\mathfrak F_\infty|\le Cr^{-\eta}.
\]

\emph{\bf Step 3. Identification of the limit.}
Let $R_i\to\infty$. By the uniform estimates on compact annuli, a diagonal subsequence satisfies
\[
 z_{R_i}\longrightarrow H\quad\text{in }C^2_{\rm loc}(\mathbb R^n\setminus\{0\}).
\]
The critical estimate and \eqref{eq:integrable-defect} imply
\[
 |H(y)|\le C|y|^{-m},\qquad \cL_\infty H=0,
\]
Here $\cL_\infty z_R(y)=R^{m+d+2}(\cL_\infty h)(Ry)$.
Thus $z(s,\theta)=e^{ms}H(e^s\theta)$ is bounded and solves $\cP z=0$. By \cref{thm:highdim-cylinder-Liouville},
\[
 H(y)=B|y|^{-m}\psi_*(\theta)
\]
for some constant $B$. Homogeneity gives the exact flux scaling
\[
 \cJ[z_R](y)=R^{m+\nu_*+d+1}\cJ[h](Ry)=R^{n-1}\cJ[h](Ry),
 \qquad \int_{S_1}\cJ[z_R]\cdot e_r\,dS=\mathfrak F(R).
\]
Passing to the limit on $S_1$ and using \eqref{eq:Wronskian-detection} yields
\[
 B\tau_*=\mathfrak F_\infty,\qquad B=B_*:=\frac{\mathfrak F_\infty}{\tau_*}.
\]
Since $\tau_*<0$, the value of $B$ is independent of the subsequence. Therefore the full family converges,
\[
 z_R\longrightarrow B_*|y|^{-m}\psi_*(\theta)
 \quad\text{in }C^2_{\rm loc}(\mathbb R^n\setminus\{0\}).
\]
Scaling back from the unit sphere gives
\[
 D^j(h-B_*r^{-m}\psi_*)=o(r^{-m-j}),\qquad j=0,1,2,
\]
uniformly in $\theta$. Finally, $W=W_0 e^h$, $h=O(r^{-m})$ and $W_0=1+O(r^{-2})$ give
\[
 W=W_0+B_*r^{-m}\psi_*+o(r^{-m}).
\]
Using the two definitions of $W_0$ in \eqref{eq:critical-base-parametrix} gives the claimed expansions and the flux formula \eqref{eq:main-flux}. Since $\psi_*>0$, the coefficient is unique.
\end{proof}

\section{Geometric realization of a nonintegral indicial root}
\label{sec:geometric-realization}

\begin{proof}[Proof of \cref{thm:geometric-model}]
Let $\mathcal W^{\mathrm{mod}}$ be the algebraic Weyl tensor in
\cref{prop:explicit-indicial-model}. Let $g_{\mathrm{rd}}$ denote the
standard round metric on $\mathbb S^{14}$, and fix $p\in\mathbb S^{14}$.
Choose geodesic normal coordinates $x=(x^1,\ldots,x^{14})$ at $p$.
Let $\rho$ be a smooth cutoff function supported in this coordinate
neighborhood such that $\rho=1$ near $p$. Define
\begin{equation}\label{eq:weyl-metric-perturbation}
 h_{ij}(x)=\frac{1}{3}\rho(x)\mathcal W^{\mathrm{mod}}_{iajb}x^ax^b,
\end{equation}
and extend $h$ by zero to $\mathbb S^{14}$. For $\varepsilon>0$, set
\begin{equation}\label{eq:perturbed-round-metric}
 g_\varepsilon=g_{\mathrm{rd}}+\varepsilon h.
\end{equation}
Since
\[
 \|g_\varepsilon-g_{\mathrm{rd}}\|_{C^2(\mathbb S^{14})}
 \le C\varepsilon,
\]
$g_\varepsilon$ is a smooth Riemannian metric for sufficiently small
$\varepsilon$. For the round metric,
\[
 (A_{g_{\mathrm{rd}}})^\sharp=\frac12 I.
\]
The Schouten tensor depends continuously on the metric and its first
two derivatives. Thus, after decreasing $\varepsilon$ if necessary,
\begin{equation}\label{eq:positive-schouten-model}
 (A_{g_\varepsilon})^\sharp\ge\frac14 I
 \qquad\text{on }\mathbb S^{14}.
\end{equation}
In particular, $g_\varepsilon$ is strictly $\Gamma_3$-admissible.

We compute the Weyl tensor at $p$. Since $h(p)=0$ and $Dh(p)=0$,
\[
 (g_\varepsilon)_{ij}(p)=\delta_{ij},\qquad
 \partial_a(g_\varepsilon)_{ij}(p)=0.
\]
Moreover,
\[
 \partial_{ab}h_{ij}(p)
 =\frac13\bigl(\mathcal W^{\mathrm{mod}}_{iajb}
                   +\mathcal W^{\mathrm{mod}}_{ibja}\bigr).
\]
With the curvature convention used in \cref{lem:geometric-jets},
the curvature tensor at a point where the first derivatives of the
metric vanish is given by
\[
 R_{iajb}=\frac12\bigl(
 \partial_{aj}g_{ib}+\partial_{ib}g_{aj}
 -\partial_{ij}g_{ab}-\partial_{ab}g_{ij}\bigr).
\]
Using the symmetries of $\mathcal W^{\mathrm{mod}}$, we obtain
\begin{equation}\label{eq:curvature-increment-model}
 \operatorname{Rm}_{g_\varepsilon}(p)
 =\operatorname{Rm}_{g_{\mathrm{rd}}}(p)
   -\varepsilon\mathcal W^{\mathrm{mod}}.
\end{equation}
Since $\mathcal W^{\mathrm{mod}}$ has zero Ricci contraction and the
metric at $p$ is unchanged,
\[
 \operatorname{Ric}_{g_\varepsilon}(p)=13g_\varepsilon(p),
 \qquad R_{g_\varepsilon}(p)=182.
\]
The round metric has vanishing Weyl tensor. Hence
\begin{equation}\label{eq:realized-weyl-tensor}
 \mathcal W_{g_\varepsilon}(p)
 =-\varepsilon\mathcal W^{\mathrm{mod}}\ne0.
\end{equation}

The conformal normalization in Section~\ref{sec:green-end} does not
change the Weyl tensor at $p$ in the chosen orthonormal frame.
By \eqref{eq:C0-Weyl},
\begin{align}
 C_{0,\varepsilon}(\theta)=\frac{2\varepsilon}{3}
   \mathcal W^{\mathrm{mod}}_{iajb}\theta^a\theta^b\notag=\varepsilon\left(
   2(J\theta)\otimes(J\theta)
   -\frac{2}{13}(I-\theta\otimes\theta)\right)\notag=\varepsilon C_0^{\mathrm{mod}}(\theta).
 \label{eq:realized-cell-coefficient}
\end{align}
Let $\varphi_2^{\mathrm{mod}}$ be the positive spherical cell in
\cref{prop:explicit-indicial-model}. By the linearity of $K_2$,
\[
 K_2[\varepsilon\varphi_2^{\mathrm{mod}}]+C_{0,\varepsilon}
 =\varepsilon\bigl(K_2[\varphi_2^{\mathrm{mod}}]
                   +C_0^{\mathrm{mod}}\bigr)
 \in\partial\Gamma_3.
\]
The uniqueness in \cref{thm:first-cell} gives
\begin{equation}\label{eq:realized-cell-scaling}
 \varphi_{2,\varepsilon}=\varepsilon\varphi_2^{\mathrm{mod}}.
\end{equation}
Consequently,
\[
 S_{4,\varepsilon}=\varepsilon S_4^{\mathrm{mod}},\qquad
 T^2(S_{4,\varepsilon})
 =\varepsilon^2T^2(S_4^{\mathrm{mod}}).
\]
The indicial operators and their principal eigenvalues therefore
satisfy
\begin{equation}\label{eq:realized-pencil-scaling}
 L_{\mu,\varepsilon}=\varepsilon^2L_\mu^{\mathrm{mod}},\qquad
 \lambda_\varepsilon(\mu)=\varepsilon^2\lambda_{\mathrm{mod}}(\mu).
\end{equation}
Thus the positive principal indicial root does not depend on
$\varepsilon$. By \cref{prop:explicit-indicial-model},
\begin{equation}\label{eq:realized-principal-root}
 \mu_*=\frac{37-\sqrt5}{11}\in(3,4).
\end{equation}
In particular, $\mu_*\notin\mathbb N$ and
$\mu_*\ne n-4k+2=4$. Finally,
\[
 \mu_{\Gamma_3}^+=\frac{14-3}{3}=\frac{11}{3}>1.
\]
The existence and uniqueness theorem of Li--Nguyen
\cite[Theorem 1.2]{LiNguyenGreen} gives a normalized positive
$\Gamma_3$-Green function $v_\varepsilon$ on
$\mathbb S^{14}\setminus\{p\}$. With
$\widetilde g_\varepsilon=v_\varepsilon^{\frac{1}{3}}g_\varepsilon$,
it satisfies
\[
 \lambda_{\widetilde g_\varepsilon}
 (A_{\widetilde g_\varepsilon})\in\partial\Gamma_3
 \quad\text{on }\mathbb S^{14}\setminus\{p\}
\]
in the viscosity sense, together with
\[
 \lim_{x\to p}d_{g_\varepsilon}(x,p)^{12}v_\varepsilon(x)=1.
\]
Since $14>4\cdot3$ and $\mathcal W_{g_\varepsilon}(p)\ne0$,
\cref{thm:high-dim-main} applies. The corresponding Green end has
the expansion
\[
 \begin{aligned}
 W_\varepsilon(r,\theta)
 =1-r^{-2}\varphi_{2,\varepsilon}(\theta)
       -r^{-3}\varphi_{3,\varepsilon}(\theta)+B_{*,\varepsilon}r^{-\mu_*}\psi_*(\theta)
       +o(r^{-\mu_*}),
 \end{aligned}
\]
where $\mu_*$ is given by \eqref{eq:realized-principal-root}.
This proves the theorem.
\end{proof}

\section*{Declarations}
\textbf{Funding.} The authors thank Dr. Bin Deng for helpful discussions and friendly suggestions during their visit to the University of Science and Technology of China.
This work was supported by the University of Science and Technology of China--Xinjiang Normal University Cooperative Development Joint Fund (Grant No.~XJNULH2501) and the
National Natural Science Foundation of China (Grant No.~12661041).

\textbf{Use of artificial intelligence.} The authors used ChatGPT (OpenAI) in the development and checking of some algebraic and differential-geometric calculations and proof steps, and for language editing. The authors take full responsibility for the mathematical arguments, calculations, references and conclusions of the manuscript.

\textbf{Conflict of interest.} The authors declare that they have no conflict of interest.

\printauthorinformation

\end{document}